\documentclass[reqno,11pt,letterpaper]{amsart}
\usepackage[T1]{fontenc}
\usepackage[utf8]{inputenc}
\usepackage{lmodern,mathtools,amssymb,amsthm,microtype}
\usepackage[textwidth=449.55356pt,hcentering,vmargin=26.2mm,headheight=14pt,headsep=15pt,footskip=25pt]{geometry}
\usepackage[hidelinks,bookmarksnumbered=true,pdfencoding=auto,psdextra]{hyperref}
\microtypesetup{expansion=false}
\hypersetup{pdftitle={Filtered Tensor Products of Lie Conformal Modules II: Associativity, Obstructions and the Pentagon},pdfauthor={Jose I. Liberati}}
\allowdisplaybreaks[1]
\newtheorem{theorem}{Theorem}[section]
\newtheorem{proposition}[theorem]{Proposition}
\newtheorem{lemma}[theorem]{Lemma}
\newtheorem{corollary}[theorem]{Corollary}
\theoremstyle{definition}
\newtheorem{definition}[theorem]{Definition}
\newtheorem{example}[theorem]{Example}
\theoremstyle{remark}
\newtheorem{remark}[theorem]{Remark}
\numberwithin{equation}{section}
\newcommand{\C}{\mathbb C}
\newcommand{\Z}{\mathbb Z}
\newcommand{\Vir}{\operatorname{Vir}}
\DeclareMathOperator{\rank}{rank}
\DeclareMathOperator{\spanC}{span_{\C}}
\DeclareMathOperator{\Cur}{Cur}

\title[Filtered tensor products II]{Filtered Tensor Products of Lie Conformal Modules II:\\
Associativity, Obstructions and the Pentagon}
\author[Jos\'e I. Liberati]{Jos\'e I. Liberati}
\address{CIEM, CONICET, Medina Allende y Haya de la Torre, Ciudad Universitaria, 5000 C\'ordoba, Argentina}
\email{joseliberati@gmail.com}
\date{December 30, 2026}
\keywords{Lie conformal algebra, filtered tensor product, intertwining operator, associativity, Virasoro module, coherence}

\begin{document}

\begin{abstract}
A change of parentheses in the filtered tensor product of Lie conformal
modules can change the rank. We identify the two submodules that
obstruct the canonical change of variables and reduce their vanishing to finitely many coefficient
equalities when the filtrations are specified by degrees on finite
generating sets.
If the lowest allowed filtration level spans the last factor after
localization at the nonzero translation polynomials, the forward
comparison is a strict surjection. The corresponding hypothesis on
the first factor gives the reverse comparison. Modules satisfying this
condition form a symmetric semimonoidal category. More generally, any
two defined paths of comparisons and transpositions with the same
endpoints and leaf permutation agree, even for noninvertible
comparisons. We give a sufficient condition for an iterated product
to represent all bounded multilinear operations. For nonzero finite
free Virasoro modules with basis filtrations preserved by the
difference between the zero mode and translation, we compute both
obstruction ranks for triples and prove that the multilinear
condition is also necessary. With the zero module included,
fourth-power ranks identify the largest tensor-closed full subcategory
of this class with an invertible associator. An abelian example
separates canonical associativity from trilinear universality for
targets in $\mathcal C_1$ ($F_0=0$).
\end{abstract}
\maketitle

\section{Introduction}

Consider the Virasoro conformal algebra with generator $L$. Let
$M_{1,0}$ be free of rank one over the translation ring $\C[\partial]$,
with generator $a$ and action $L_\lambda a=(\partial+\lambda)a$.
Let $X$ be the rank-two extension with basis $x_0,x_1$ and action
\[
 L_\lambda x_0=(\partial+\lambda)x_0,\qquad
 L_\lambda x_1=(\partial+3\lambda)x_1+
                       \lambda^2(2\partial+\lambda)x_0 .
\]
Use the basis filtrations assigning degrees $1,1,3$ to $a,x_0,x_1$,
respectively, with translation raising the degree by one. Impose the lower bound one at each stage of
the filtered tensor product $\boxtimes$ of Part~I~\cite{I}. Then
\[
 \begin{aligned}
 \rank\big((M_{1,0}\boxtimes M_{1,0})\boxtimes X\big)&=4,\\
 \rank\big(M_{1,0}\boxtimes(M_{1,0}\boxtimes X)\big)&=7 .
 \end{aligned}
\]
Here and below rank is measured over $\C[\partial]$. In this example
the canonical map from the second product to the first exists and has
kernel of rank three. If we replace the first copy of $M_{1,0}$ by
$X$, the two ranks become $22$. The resulting modules are isomorphic
by reversal of the three factors, yet the canonical change of
parentheses fails in both directions. We prove these assertions in
Section~\ref{sec:vir}.

For $R=0$, Part~I~\cite[\S8]{I} already exhibits a triple whose two
iterations have ranks two and three. The nonsplit extension $X$
illustrates Theorem~\ref{thm:defect}. Ranks depend only on excesses
and are unchanged for the split sum $M_{1,0}\oplus M_{3,0}$ in the same
degrees. We compute the kernel of the reverse comparison and distinguish
isomorphism from canonical reassociation at equal ranks.

The source of the discrepancy is the bound imposed at the first
multiplication. Part~I represents polynomial intertwining operators
with a prescribed filtration estimate by a quotient of a module of
formal coefficients. In a triple product the estimate on total order
is independent of the parentheses. Each choice of an inner pair
imposes a further constraint on that pair alone. A coefficient
discarded there may still contribute to a trilinear operation
satisfying the total estimate. This leads to three separate questions.
When does the formal change of variables induce a map in one
direction? When does it induce an isomorphism? Which coherence
identities hold for the maps that exist?

\subsection{The problem of composition}
For ordinary multicategories, the distinction between universal
arrows and stability of universality under composition is made
explicit in \cite[Definition~8.1 and Remark~8.2]{Hermida} and
\cite[Definition~3.6 and Remark~3.7]{BL}. In the present setting we
can compare the two classes of trilinear operations that factor
through the iterated products. Equality of these classes tests
canonical associativity. Identifying either class with \emph{all}
bounded trilinear operations is a separate question. The distinction
is expressed by the two projections in
Proposition~\ref{prop:trilinear}. In Example~\ref{ex:proper} the
two projections have the same nonzero kernel. The equal-rank
Virasoro example rules out a globally
defined canonical comparison in either direction. A skew monoidal
structure would require a globally defined associativity map.

The parameter change itself has a familiar origin. In the pseudotensor
formalism of Bakalov, D'Andrea and Kac
\cite[Section~3, (3.4)--(3.5)]{BDK}, take $H=\C[\partial]$ with
$\partial$ primitive. For an $H$-module $W$ one can identify
$H^{\otimes 3}\otimes_H W$ with $W[\gamma,\mu]$ by letting the three
copies of $\partial$ act as $-\gamma,-\mu,\partial+\gamma+\mu$.
Indeed the balancing relation fixes their sum to be output
translation and eliminates the third variable. The coproduct makes
$\gamma+\mu$ the parameter of the first two inputs taken together.
This explains the preliminary reassociation in
Section~\ref{sec:descent}. The question of descent involves the
submodules generated by the filtration bounds.

Several tensor constructions motivate the problem. Kac
\cite[Section~6, Remark~6.1]{Kac} considers
$\operatorname{Chom}(U^*,V)$ with $U^*=\operatorname{Chom}(U,\C)$.
Here a conformal linear map from $U$ to $V$ is a $\C$-linear map
$f_\lambda:U\to V[\lambda]$ satisfying
$f_\lambda(\partial u)=(\partial+\lambda)f_\lambda(u)$, with
$(\partial f)_\lambda=-\lambda f_\lambda$. Even for the zero
conformal algebra the two constructions can have different ranks.
Take free rank-one $U,V$ with basis filtrations assigning degree one
to their generators. With zero translation on $\C$, evaluation on
the generator of $U$ identifies $U^*$ with $\C[\nu]$ with translation
$-\nu$. Evaluation at its free generator $1$ now identifies
$\operatorname{Chom}(U^*,V)$ with
$V[\lambda]$, of infinite rank. The filtered product at bound one is
free of rank one by Lemma~\ref{lem:normal} and
\eqref{eq:tensor-definition}, since only the coefficient of order
zero on the two generators survives.

For vertex algebra modules, the associativity criterion of
\cite[Section~6, Theorem~6.4]{LV} uses uniform bounds for expansions
of the two iterates. Here the lower filtration bound already gives
polynomials on each tuple of inputs. The issue is which relations
these polynomials satisfy. An earlier formal coefficient construction
for Lie conformal modules occurs in \cite[Section~3]{LC}, cited only
for historical context since that preprint was withdrawn. We use the
bounded construction of Part~I and give all proofs needed for its
iteration.

\subsection{Results}
Section~\ref{sec:binary} fixes a lower bound $p$, called an
\emph{anchor}, for each filtered module $M$ with filtration
$F_\bullet M$. Thus $F_{p-1}M=0$, and $F_pM$ is allowed to vanish.
The product of modules with anchors $p,q$ has anchor $p+q-1$.
For three modules $M,N,P$ write $W_L,W_R$ for their left and right
iterations. Before imposing the bounds there is a triangular
isomorphism $A$ between the two modules of coefficients. We compute
the full kernels $\mathcal D_L,\mathcal D_R$ of the projections onto
$W_L,W_R$. The exact criterion of Theorem~\ref{thm:exact} is
\[
 \text{canonical reassociation is an isomorphism}
 \quad\Longleftrightarrow\quad A(\mathcal D_L)=\mathcal D_R .
\]
Each inclusion governs one direction of descent. After imposing the
common outer bound, only the images of the inner relations remain to
be tested. Proposition~\ref{prop:finite-test} reduces this to a finite
list of coefficients for degree filtrations on finite generating sets.

The condition on an individual factor used in
Sections~\ref{sec:torsion}--\ref{sec:pentagon} is
\[
 \textup{(D)}\qquad M/\C[\partial]F_pM
                 \text{ is torsion over }\C[\partial].
\]
Theorem~\ref{thm:partial} gives a strict surjection $W_L\to W_R$ under
\textup{(D)} on $P$, and a strict surjection $W_R\to W_L$ under
\textup{(D)} on $M$. Together these give inverse isomorphisms for
arbitrary $N$. No finite generation is needed. In
Theorem~\ref{thm:closure} we determine every filtration level of a
product of two objects satisfying \textup{(D)}. This proves closure
and allows the comparisons to be iterated. Theorem~\ref{thm:coherence}
proves coherence whenever the individual maps along the paths exist.
In particular, invertibility is unnecessary for the pentagon.
By Theorem~\ref{thm:arity}, an iterated product represents all bounded
multilinear operations if, for each intermediate product, every factor
outside that product satisfies \textup{(D)}. There is a
unit on normalized current modules, while a unit on the full
subcategory satisfying \textup{(D)} is impossible.

Our examples use the rank-one Virasoro modules and the current
modules of \cite[Examples~2.2--2.3]{CK}, as well as the Virasoro
extensions of Cheng, Kac and Wakimoto~\cite{CKW}. Consider three
nonzero finite free Virasoro modules with basis filtrations. Suppose
that $L_{(0)}-\partial$ preserves the filtration on each module,
where $L_{(0)}$ denotes the constant term of the action of $L$.
Theorem~\ref{thm:defect} proves the necessity of the respective
conditions on the outer factors. In arbitrary arity,
Corollary~\ref{cor:tree-vir} proves the necessity of the condition
of Theorem~\ref{thm:arity} for nonzero inputs.
For the maximality statement and the monoidal equivalence, we include
the zero module in this class.
Within this class a tensor-closed
full subcategory admits an associativity isomorphism exactly when
the two fourth powers below have equal ranks for every object of
the subcategory. Indeed, let $U$ have rank $n$ and
basis degrees $p+d_i$ relative to its anchor $p$, and put
$T=U\boxtimes U$. Theorem~\ref{thm:fourth} gives
\[
 \rank\big(U\boxtimes(U\boxtimes T)\big)-\rank(T\boxtimes T)
       =n^3\sum_{i=1}^n\sum_{j=1}^{d_i} j^2 .
\]
This identifies the largest associative full subcategory within the
stated class. Its unit is $M_{1,0}$ with anchor one, and we identify
it as a symmetric monoidal category with the finite-dimensional
representations of a two-dimensional abelian Lie algebra
(Corollary~\ref{cor:vir-abelian}). A quotient
argument extends the directional criterion to further Virasoro
extensions. Outside this class, Examples~\ref{ex:vir-trivial}
and~\ref{ex:abelian-outer} show that both canonical comparisons can
exist for nonzero iterated products even when both outer factors fail
\textup{(D)}. We conclude with an abelian
family on which the canonical associator exists for every triple
although no member satisfies \textup{(D)}. In Example~\ref{ex:proper},
trilinear universality fails when targets range over the ambient
category $\mathcal C_1$ of filtered modules $W$ with $F_0W=0$.

Part~III~\cite{III} takes up the question of which objects can serve
as units. Under a generation hypothesis on the saturated filtration,
it classifies units for the canonical associator and symmetry on
nonzero full replete subcategories that are closed under $\boxtimes$
and consist of finite-rank modules. It also constructs internal Homs and relates
the filtered conformal dual to scalar evaluation and categorical duality.

\section{The binary tensor product and anchors}\label{sec:binary}

We recall the construction of \cite[Sections~2 and~5--8]{I} and
give the details needed to iterate it. The distinction between a
formal action and a polynomial action will matter at the intermediate
stage of the iteration.

\subsection{Modules and filtrations}
All vector spaces and unmarked tensor products are over $\C$.
The variables $\lambda,\mu,\gamma,\eta$ denote commuting indeterminates.
We work with ordinary Lie conformal algebras and one translation $\partial$.

\begin{definition}
A \emph{Lie conformal algebra} $R$ is a $\C[\partial]$-module with
a bilinear bracket $(a,b)\mapsto [a_\lambda b]\in R[\lambda]$ satisfying
\begin{align*}
 [(\partial a)_\lambda b]&=-\lambda[a_\lambda b],
 & [a_\lambda(\partial b)]&=(\partial+\lambda)[a_\lambda b],\\
 [a_\lambda b]&=-[b_{-\lambda-\partial}a],
\end{align*}
and
\[
 [a_\lambda[b_\mu c]]-[b_\mu[a_\lambda c]]
       =[[a_\lambda b]_{\lambda+\mu}c].
\]
In a substitution involving $\partial$, powers of $\partial$ act on
the output coefficients. In particular, in the skew-symmetry formula
one first forms $[b_\nu a]$ and then substitutes $\nu=-\lambda-\partial$.
\end{definition}

Following \cite{I}, an $R$-module $M$ is a $\C[\partial]$-module with
a bilinear action $(a,u)\mapsto a_\lambda u\in M[[\lambda]]$ satisfying
\begin{align*}
 (\partial a)_\lambda u&=-\lambda a_\lambda u,\qquad
 a_\lambda(\partial u)=(\partial+\lambda)a_\lambda u,\\
 a_\lambda(b_\mu u)-b_\mu(a_\lambda u)&=[a_\lambda b]_{\lambda+\mu}u.
\end{align*}
It is \emph{conformal} if $a_\lambda u\in M[\lambda]$ for every $a,u$.
A module is \emph{finite} if it is finitely generated over
$\C[\partial]$. We write
\[
 [a_\lambda b]=\sum_{n\ge0}\frac{\lambda^n}{n!}a_{(n)}b,
 \qquad a_\lambda u=\sum_{n\ge0}\frac{\lambda^n}{n!}a_{(n)}u .
\]
An $R$-homomorphism is a $\C[\partial]$-linear map commuting with all
modes $a_{(n)}$. An $R$-submodule is a $\C[\partial]$-submodule
stable under all these modes.

All filtrations $F_\bullet$ are increasing, exhaustive and indexed
by $\Z$. We fix a filtered Lie conformal algebra $R$. For $M$ an
$R$-module the compatibility conditions are
\begin{equation}\label{eq:filtration}
 \partial F_iM\subseteq F_{i+1}M,\qquad
 (F_sR)_{(n)}F_iM\subseteq F_{s+i-n-1}M\qquad(n\ge0).
\end{equation}
The filtration on $R$ itself satisfies \eqref{eq:filtration} for the
adjoint action. Filtration levels are vector subspaces.
Submodules carry the intersection filtration and quotients the image
filtration unless specified otherwise. A filtered homomorphism
preserves each level. It is \emph{strict} if the image of each level
is the intersection of the image with the corresponding target level.

For $h\in\Z$, write $\mathcal C_h$ for the category of filtered
$R$-modules $W$ with $F_{h-1}W=0$, and filtered $R$-homomorphisms.
Every such $W$ is conformal. Indeed $a_{(n)}w=0$ for $a\in F_sR$,
$w\in F_iW$ and $n\ge s+i-h$.

\begin{definition}\label{def:intertwiner}
Let $M,N,W$ be filtered $R$-modules. A \emph{filtered formal
intertwining operator} from $M,N$ to $W$
is a bilinear map
$I_\gamma(u,v)=\sum_{n\ge0}\gamma^n I_{(n)}(u,v)/n!$ with values
in $W[[\gamma]]$ such that
\begin{align}
 I_\gamma(\partial u,v)&=-\gamma I_\gamma(u,v),\label{eq:sesq1}\\
 I_\gamma(u,\partial v)&=(\partial+\gamma)I_\gamma(u,v),\label{eq:sesq2}\\
 a_\lambda I_\gamma(u,v)
   &= I_{\gamma+\lambda}(a_\lambda u,v)+I_\gamma(u,a_\lambda v),
       \label{eq:intertwiner-jacobi}\\
 I_{(n)}(F_iM,F_jN)&\subseteq F_{i+j-n-1}W.\label{eq:intertwiner-bound}
\end{align}
When $W$ is conformal and the values are polynomials, we call $I$
a \emph{filtered intertwining operator}. For $W\in\mathcal C_h$ the
bound forces $I_{(n)}(u,v)=0$ for $n\ge i+j-h$ on these inputs.
\end{definition}

Here we extend the definition of Part~I to inputs with formal actions.
For instance, the coefficient of $\lambda^m\gamma^n$ in
$I_{\gamma+\lambda}(a_\lambda u,v)$ uses only $a_{(i)}u$ with
$0\le i\le m$. All formal identities below are read coefficientwise.
In a change of formal variables by homogeneous linear forms the
total degree of each term is preserved.

\subsection{The preliminary module}
For filtered $R$-modules $M,N$ set
\[
 \mathcal F_0(M,N)=\C[t]\otimes M\otimes N,\qquad
 u\otimes_\gamma v=\sum_{n\ge0}\frac{\gamma^n}{n!}
                 (t^n\otimes u\otimes v).
\]
Here $t$ records a coefficient index. Give this space diagonal
translation on the last two factors and the action
\begin{equation}\label{eq:raw-action}
 a_\lambda(u\otimes_\gamma v)
   =(a_\lambda u)\otimes_{\gamma+\lambda}v+
                       u\otimes_\gamma(a_\lambda v).
\end{equation}
Let $J_1$ be the span of the coefficients of
\[
 j_\gamma(u,v)=(\partial u)\otimes_\gamma v+
                                    \gamma(u\otimes_\gamma v).
\]
Write $\mathcal F_1(M,N)=\mathcal F_0(M,N)/J_1$ and denote the
class of $t^n\otimes u\otimes v$ by $x_n(u,v)$. As in Part~I,
we write
\[
 u\boxtimes_\gamma v=\sum_{n\ge0}\frac{\gamma^n}{n!}x_n(u,v)
\]
for the series of classes.

\begin{lemma}\label{lem:preliminary}
The preceding construction gives a filtered $R$-module
$\mathcal F_1(M,N)$, possibly nonconformal. With $x_{-1}=0$,
its structure is given by
\begin{align}
 x_n(\partial u,v)&=-n x_{n-1}(u,v),\label{eq:coefficient-first}\\
 x_n(u,\partial v)&=\partial x_n(u,v)+n x_{n-1}(u,v),
                                             \label{eq:coefficient-second}\\
 a_{(m)}x_n(u,v)
 &=\sum_{i=0}^m\binom mi x_{n+m-i}(a_{(i)}u,v)
                      +x_n(u,a_{(m)}v),\label{eq:coefficient-action}\\
 F_d\mathcal F_1(M,N)
 &=\sum_{\substack{i,j\in\Z,\ n\ge0\\i+j-n-1\le d}}
 \spanC\{x_n(u,v):u\in F_iM,\ v\in F_jN\}.
                                             \label{eq:coefficient-filtration}
\end{align}
For every filtered $R$-module $W$, the rule
$x_n(u,v)\mapsto I_{(n)}(u,v)$ identifies filtered formal
intertwining operators with filtered $R$-homomorphisms
$\mathcal F_1(M,N)\to W$.
\end{lemma}

\begin{proof}
On $\mathcal F_0$ the first action identity for $\partial a$ follows
from \eqref{eq:raw-action}. Applying $a_\lambda$ to the sum of the
two input translations gives the diagonal translation of
\eqref{eq:raw-action} plus $\lambda$ times that formula. In the
commutator of $a_\lambda$ and $b_\mu$ the two terms involving
actions on different factors are
\[
 (a_\lambda u)\otimes_{\gamma+\lambda}(b_\mu v),\qquad
 (b_\mu u)\otimes_{\gamma+\mu}(a_\lambda v)
\]
in either order of application. They cancel. The remaining terms are
\[
 ([a_\lambda b]_{\lambda+\mu}u)\otimes_{\gamma+\lambda+\mu}v
      +u\otimes_\gamma([a_\lambda b]_{\lambda+\mu}v),
\]
by Jacobi on each factor. This proves Jacobi on $\mathcal F_0$.
The relations are stable since
\begin{align*}
 \partial j_\gamma(u,v)
   &= j_\gamma(\partial u,v)+j_\gamma(u,\partial v),\\
 a_\lambda j_\gamma(u,v)
   &=j_{\gamma+\lambda}(a_\lambda u,v)+j_\gamma(u,a_\lambda v).
\end{align*}
The second formula uses $a_\lambda\partial u=(\partial+\lambda)a_\lambda u$.

Taking coefficients gives \eqref{eq:coefficient-first}--\eqref{eq:coefficient-action}.
In \eqref{eq:coefficient-filtration} translation raises the assigned
level by at most one. For $a\in F_sR$, the term indexed by $i'$ in
the sum in \eqref{eq:coefficient-action} has level at most
\[
 (s+i-i'-1)+j-(n+m-i')-1=(i+j-n-1)+s-m-1.
\]
The last term has the same bound. This proves compatibility.
Finally, \eqref{eq:sesq1} kills $J_1$, and adding
\eqref{eq:sesq1} and \eqref{eq:sesq2} gives linearity for diagonal
translation. Equations \eqref{eq:intertwiner-jacobi} and
\eqref{eq:intertwiner-bound} give precisely equivariance and
filtration preservation. Conversely, applying a filtered
$R$-homomorphism to the series of classes gives all four identities.
The coefficients span the source, proving uniqueness.
\end{proof}

\subsection{The lower bound}
If $S$ is a subspace of an $R$-module, denote by $\langle S\rangle_R$
the submodule generated by $S$ under $\partial$ and all modes. Put
\begin{equation}\label{eq:tensor-definition}
 K_h(M,N)=\langle F_{h-1}\mathcal F_1(M,N)\rangle_R,\qquad
 T_h(M,N)=\mathcal F_1(M,N)/K_h(M,N).
\end{equation}
The classes $u\boxtimes^h_{(n)}v$ of $x_n(u,v)$ are the divided-power
coefficients of $u\boxtimes^h_\gamma v$. The filtration on $T_h$ is
the quotient filtration.

\begin{proposition}[Binary universal property]\label{prop:binary}
The module $T_h(M,N)$ belongs to $\mathcal C_h$. For $W\in\mathcal C_h$,
composition with $\boxtimes^h_\gamma$ identifies filtered
$R$-homomorphisms $T_h(M,N)\to W$ with filtered intertwining operators
from $M,N$ to $W$, naturally in $W$. The universal coefficients span
$T_h(M,N)$ over $\C$. If $M$ and $N$ are finite, so is $T_h(M,N)$.
\end{proposition}
\begin{proof}
The quotient has zero level $h-1$, so its action is polynomial.
The coefficient of order $n$ on $F_iM\times F_jN$ vanishes for
$n\ge i+j-h$, proving polynomiality of the universal operator.
The homomorphism in Lemma~\ref{lem:preliminary} for a target in
$\mathcal C_h$ kills $F_{h-1}\mathcal F_1$. Its kernel is a submodule,
so the map factors through $T_h$. The converse follows by composition,
which also proves naturality. The coefficient classes span by construction.

For finite generating sets $(u_i),(v_j)$ in levels $d_i,e_j$, the
translation identities reduce all products to coefficients on pairs
of generators and their output derivatives. For each pair only
$0\le n<d_i+e_j-h$ can contribute, a finite set. The argument allows
relations among the generators.
\end{proof}

A \emph{degree filtration} on generators $u_i$ of assigned degrees
$d_i$ is given by
$F_kM=\spanC\{\partial^a u_i:a\ge0,\ d_i+a\le k\}$.
When the generators form a free $\C[\partial]$-basis, we call this a
\emph{basis filtration}. Unless otherwise specified, assigning
degrees to a free $\C[\partial]$-basis of an algebra or a module
means that we use the basis filtration determined by those degrees.

\begin{lemma}[Free normal form]\label{lem:normal}
For free modules with bases $(u_i)$ and $(v_j)$, respectively,
\begin{equation}\label{eq:normal}
 \mathcal F_1(M,N)=
 \bigoplus_{i,j}\ \bigoplus_{n\ge0}\C[\partial]x_n(u_i,v_j).
\end{equation}
For basis filtrations the right side has the basis filtration with
$\deg x_n(u_i,v_j)=\deg u_i+\deg v_j-n-1$.
\end{lemma}
\begin{proof}
The two input translation identities prove generation.
In a free module on independent symbols $e_n^{ij}$ assign to a pair
of polynomial multiples of basis vectors the series
\[
 (B(\partial)u_i,C(\partial)v_j)\longmapsto
 B(-\gamma)C(\partial+\gamma)
             \sum_{n\ge0}\frac{\gamma^n}{n!}e_n^{ij}.
\]
It is bilinear after extension, kills the first translation relations
and intertwines total translation. It therefore defines a
$\C[\partial]$-linear inverse on the spanning family.
For $B(z)=z^a$, $C(z)=z^b$, a term of order $n$ has the form
$\partial^{b-j'}e_{n-a-j'}^{ij}$ up to a scalar, where
$0\le j'\le b$ and $n-a-j'\ge0$. Its assigned level is
$\deg u_i+\deg v_j+a+b-n-1$. This checks the filtration of the inverse.
The forward map is filtered by \eqref{eq:coefficient-filtration}.
\end{proof}

\subsection{Anchored modules}
An object is a pair $(p,M)$ with $p\in\Z$ and $M\in\mathcal C_p$.
The \emph{anchor} $p$ is specified, and $F_pM$ may be zero. A morphism
$f:(p,M)\to(p',M')$ is an $R$-homomorphism satisfying
\begin{equation}\label{eq:anchored-morphism}
             f(F_iM)\subseteq F_{i+p'-p}M'\qquad(i\in\Z).
\end{equation}
We suppress the anchor where it is clear from context.

\begin{proposition}\label{prop:bifunctor}
The product
\[
 (p,M)\boxtimes(q,N)
     =\bigl(p+q-1,T_{p+q-1}(M,N)\bigr)
\]
is a bifunctor on anchored modules and preserves surjections in
each variable. With the normalization $F_i(\Sigma_p M)=F_{i+p-1}M$
one has
\begin{equation}\label{eq:normalization}
 T_1(\Sigma_pM,\Sigma_qN)\simeq\Sigma_{p+q-1}T_{p+q-1}(M,N).
\end{equation}
\end{proposition}
\begin{proof}
For $f$ as above and $g:(q,N)\to(q',N')$, the map
$x_n(u,v)\mapsto x_n(f(u),g(v))$ is $R$-linear by the coefficient
formulas. It shifts levels by at most $(p'-p)+(q'-q)$ and carries the
piece below $p+q-1$ into the piece below $p'+q'-1$. It therefore
maps the generated kernel into the target kernel. Identities and
composition agree on coefficients. Surjectivity follows by lifting
the input vectors of each target coefficient. Normalization lowers
the two input level indices by $p-1$ and $q-1$, respectively.
It lowers the coefficient level index by $p+q-2$, identifying the
pieces below the respective bounds and hence their generated kernels.
This proves \eqref{eq:normalization} naturally.
\end{proof}

\begin{proposition}[Transposition]\label{prop:transpose}
For every fixed bound $h$ there is a filtered isomorphism, natural
in filtered input maps,
\begin{equation}\label{eq:transpose}
 \tau_{M,N}:T_h(M,N)\longrightarrow T_h(N,M),\qquad
 u\boxtimes^h_\gamma v\longmapsto v\boxtimes^h_{-\gamma-\partial}u.
\end{equation}
Its inverse is $\tau_{N,M}$. At $h=p+q-1$ it is natural for
anchored morphisms.
\end{proposition}
\begin{proof}
For a filtered intertwining operator $I$ with target $W\in\mathcal C_h$,
put $I^\tau_\gamma(v,u)=I_{-\gamma-\partial}(u,v)$.
Substituting into the second translation formula gives the factor
$-\gamma$ on $\partial v$, and the first gives $\partial+\gamma$
on $\partial u$. In applying $a_\lambda$, an output $\partial$ becomes
$\partial+\lambda$. To justify the substitution, write \eqref{eq:intertwiner-jacobi}
with operator parameter $\sigma$. For fixed $m$ the coefficient of
$\lambda^m$ in each term is polynomial in $\sigma$. Indeed, on the
right only input modes of order at most $m$ occur, each giving a
polynomial. Substituting $\sigma=-\gamma-\partial-\lambda$ is therefore
finite at each $\lambda$-degree. We obtain
\[
 a_\lambda I^\tau_\gamma(v,u)
   = I_{-\gamma-\partial}(a_\lambda u,v)
     +I_{-\gamma-\partial-\lambda}(u,a_\lambda v),
\]
the required two terms for $I^\tau$.
The coefficient of order $n$ is a sum of multiples of
$\partial^{k-n}I_{(k)}(u,v)$ for $k\ge n$. This is a finite sum,
and each summand belongs to $F_{i+j-n-1}W$ for inputs in levels
$i,j$. Substituting twice returns $I$. Apply Proposition~\ref{prop:binary}
to the transposed universal operators. The maps are natural since
homomorphisms commute with $\partial$ and the formula is natural
on input vectors.
\end{proof}

The substitution in \eqref{eq:transpose} uses polynomiality. No
substitution involving an output derivative into an unbounded formal
series will be needed.

\begin{remark}[Failure of associativity for arbitrary $R$]\label{rem:trivial-associativity}
The example of \cite[\S8]{I} extends to every filtered Lie conformal
algebra $R$. For $d\ge1$ let $A_d=\C[\partial]a_d$ have trivial
$R$-action, anchor one and the basis filtration with $\deg a_d=d$.
In particular, $F_1A_d=0$ for $d>1$, as the definition of an anchor
allows.

By \eqref{eq:coefficient-action}, the action on
$\mathcal F_1(A_d,A_e)$ is trivial, so \eqref{eq:tensor-definition}
gives $K_1(A_d,A_e)=\C[\partial]F_0\mathcal F_1(A_d,A_e)$.
By Lemma~\ref{lem:normal}, the free generator $x_n(a_d,a_e)$ has
degree $d+e-1-n$. Thus $K_1(A_d,A_e)$ is the direct sum of the
free summands with $n\ge d+e-1$, and the remaining generators give
a filtered $R$-isomorphism
\[
 A_d\boxtimes A_e\simeq\bigoplus_{j=1}^{d+e-1} A_j .
\]
The same calculation applies to each pair of basis vectors in finite
direct sums with the direct sum filtration. Hence
\[
 \begin{aligned}
 (A_1\boxtimes A_1)\boxtimes A_2&\simeq A_1\oplus A_2,\\
 A_1\boxtimes(A_1\boxtimes A_2)&\simeq A_1^{\oplus 2}\oplus A_2 .
 \end{aligned}
\]
The ranks are two and three. Consequently, for every $R$ the product
admits no associativity isomorphism on the full category of anchored
modules, or even on its full subcategory of finite modules.
\end{remark}

\section{Reassociation and the exact descent criterion}\label{sec:descent}

Fix $M\in\mathcal C_p$, $N\in\mathcal C_q$ and $P\in\mathcal C_r$.
The anchor law gives
\begin{equation}\label{eq:parenthesizations}
 \begin{gathered}
 h=p+q+r-2,\\
 W_L=T_h(T_{p+q-1}(M,N),P),\qquad
 W_R=T_h(M,T_{q+r-1}(N,P)).
 \end{gathered}
\end{equation}
There are two successive quotients in each expression. We first
compare their sources, then compute the full kernels of both maps.
Throughout, \emph{comparison} means the map prescribed by the change
of parameters below, in the indicated direction.

\subsection{Reassociation before imposing bounds}
Set
\[
 \mathcal U_L=\mathcal F_1(\mathcal F_1(M,N),P),\qquad
 \mathcal U_R=\mathcal F_1(M,\mathcal F_1(N,P)).
\]
For instance, $(u\boxtimes_\gamma v)\boxtimes_\eta w$ in the left-hand
module denotes the formal series whose coefficient of
$\gamma^n\eta^k/(n!k!)$ is $x_k(x_n(u,v),w)$. Both inner modules are
allowed by Lemma~\ref{lem:preliminary}.

\begin{proposition}[Triangular reassociation]\label{prop:triangular}
There is a filtered $R$-isomorphism $A:\mathcal U_L\to\mathcal U_R$
determined by
\[
 A\big((u\boxtimes_\gamma v)\boxtimes_\eta w\big)
       =u\boxtimes_\gamma(v\boxtimes_{\eta-\gamma}w).
\]
Its coefficient formulas in the two directions are
\begin{align}
 A(x_k(x_n(u,v),w))&=\sum_{j=0}^n(-1)^j\binom nj
                  x_{n-j}(u,x_{k+j}(v,w)),\label{eq:A}\\
 A^{-1}(x_a(u,x_b(v,w)))&=\sum_{j=0}^a\binom aj
                  x_{b+j}(x_{a-j}(u,v),w).\label{eq:Ainverse}
\end{align}
\end{proposition}
\begin{proof}
Use $(\gamma,\eta)$ on the left and $(\gamma,\mu)$ on the right.
For each total degree the substitutions $\mu=\eta-\gamma$ and
$\eta=\gamma+\mu$ are inverse changes of coordinates on a finite
list of coefficients. Binomial expansion in divided powers gives
\eqref{eq:A} and \eqref{eq:Ainverse}.

We verify that these changes respect both stages of translation
relations. Before imposing the relations the nested coefficients
are symbols indexed by two nonnegative integers, multilinear in
$u,v,w$, with diagonal translation. On the left the first input
relation for the inner pair prescribes the multiplier $-\gamma$
on $\partial u$. The first input relation for the outer pair
prescribes $-\eta$ on the sum of the translations of $u$ and $v$.
These are all the relations, since tensoring the inner quotient
over $\C$ just imposes its relations for every outer index and
every $w$. On the right the corresponding relations prescribe
$-\mu$ on $\partial v$ and $-\gamma$ on $\partial u$.
Including the total translation, the multipliers on the three inputs
are therefore
\[
\begin{array}{c|ccc}
 &\partial u&\partial v&\partial w\\ \hline
 L&-\gamma&\gamma-\eta&\partial+\eta\\
 R&-\gamma&-\mu&\partial+\gamma+\mu .
\end{array}
\]
They agree under the substitution. Diagonal translation commutes
with the coefficient changes, so the formulas induce mutually
inverse $\C[\partial]$-linear maps.

Apply \eqref{eq:raw-action} twice. On the left the three terms
where $a_\lambda$ acts on $u,v,w$ shift $(\gamma,\eta)$ by
$(\lambda,\lambda),(0,\lambda),(0,0)$, respectively.
The substitution transforms these shifts into
$(\lambda,0),(0,\lambda),(0,0)$ in $(\gamma,\mu)$, exactly the
terms on the right. All coefficient sums are finite, so this proves
equivariance for every mode. Finally, for $u,v,w$ in levels $i,j,\ell$,
the nested coefficients of total order $t$ span, as these data vary
with $i+j+\ell-t-2\le d$, the level $d$ of either preliminary module.
This follows by using \eqref{eq:coefficient-filtration} twice.
Total order is preserved in both directions.
\end{proof}

\subsection{The two kernels}
The contributions of the inner quotients are
\begin{align}
 \mathcal I_L&=\spanC\{x_k(z,w): z\in K_{p+q-1}(M,N),\
                                   w\in P,\ k\ge0\},\label{eq:IL}\\
 \mathcal I_R&=\spanC\{x_a(u,z): u\in M,\
                    z\in K_{q+r-1}(N,P),\ a\ge0\}.\label{eq:IR}
\end{align}
These are already submodules. Diagonal translation and
\eqref{eq:coefficient-action} preserve the condition that the indicated
input belong to the inner kernel. Put
\begin{equation}\label{eq:complete-kernels}
 \mathcal D_L=\mathcal I_L+\langle F_{h-1}\mathcal U_L\rangle_R,
 \qquad
 \mathcal D_R=\mathcal I_R+\langle F_{h-1}\mathcal U_R\rangle_R .
\end{equation}

\begin{proposition}\label{prop:kernels}
The projections onto the two iterated products are strict and induce
filtered identifications
\begin{equation}\label{eq:quotient-iterations}
 W_L=\mathcal U_L/\mathcal D_L,\qquad
 W_R=\mathcal U_R/\mathcal D_R.
\end{equation}
\end{proposition}
\begin{proof}
First project onto $\mathcal F_1(T_{p+q-1}(M,N),P)$ on the left
and onto $\mathcal F_1(M,T_{q+r-1}(N,P))$ on the right. Before the
outer translation relations, the kernels are the spans of tensors
with entries in the respective inner kernels, by exactness of
tensor products of vector spaces. The new outer translation
relations are precisely the images of the old ones. In fact each
entry lifts, and translation of a lift projects to translation of its
class. Thus after imposing the relations the kernels are exactly
$\mathcal I_L,\mathcal I_R$.

Each inner class in a given level has a lift in that level. Lifting
the spanning coefficients in \eqref{eq:coefficient-filtration}
proves strictness of the two intermediate projections. In particular
they map the levels $h-1$ onto the respective levels $h-1$.
A surjective $R$-homomorphism carries a submodule generated by a
subspace onto the submodule generated by its image. The preimage
of the latter is therefore the sum of the former with the kernel
of the projection. Applying this to the final quotients proves
\eqref{eq:complete-kernels} and \eqref{eq:quotient-iterations}.
Both final maps are strict by the definition of the quotient filtration.
\end{proof}

\begin{theorem}[Exact descent criterion]\label{thm:exact}
The formula
\begin{equation}\label{eq:alpha}
 \alpha_{M,N,P}\bigl((u\boxtimes^{p+q-1}_\gamma v)
       \boxtimes^h_\eta w\bigr)
 =u\boxtimes^h_\gamma
       (v\boxtimes^{q+r-1}_{\eta-\gamma}w)
\end{equation}
defines a filtered $R$-homomorphism $W_L\to W_R$ if and only if
\begin{equation}\label{eq:forward-criterion}
 A(\mathcal D_L)\subseteq\mathcal D_R.
\end{equation}
When defined, it is a strict surjection with
\begin{equation}\label{eq:alpha-kernel}
 \ker\alpha_{M,N,P}=A^{-1}(\mathcal D_R)/\mathcal D_L.
\end{equation}
The inverse coefficient formula induces a comparison
$\beta_{M,N,P}:W_R\to W_L$ if and only if
$A^{-1}(\mathcal D_R)\subseteq\mathcal D_L$. In particular the
canonical reassociation is an isomorphism if and only if
\begin{equation}\label{eq:exact-equality}
 \boxed{A(\mathcal D_L)=\mathcal D_R.}
\end{equation}
Each comparison is unique with its prescribed formula and natural
on its domain of definition.
\end{theorem}
\begin{proof}
By Proposition~\ref{prop:kernels} the only possible rule is
$z+\mathcal D_L\mapsto A(z)+\mathcal D_R$. Independence of the
representative is \eqref{eq:forward-criterion}. Every target class
has a lift in its own level, and applying $A^{-1}$ to this lift
proves strict surjectivity. The kernel is \eqref{eq:alpha-kernel}.
In the reverse direction the rule
$y+\mathcal D_R\mapsto A^{-1}(y)+\mathcal D_L$ is well defined
exactly under the stated reverse inclusion and is then a strict
surjection by the same lifting argument with $A$. The two inclusions
give \eqref{eq:exact-equality}, in which case the induced maps are
inverse. Conversely, injectivity in \eqref{eq:alpha-kernel} forces
equality. Nested coefficients span the quotients. On each of them
the input maps commute with the scalar binomial sums, proving
uniqueness and naturality whenever the comparisons for the source
and target triples exist.
\end{proof}

Explicitly, the reverse rule is
\begin{equation}\label{eq:beta}
 \beta_{M,N,P}\bigl(u\boxtimes^h_\gamma
     (v\boxtimes^{q+r-1}_\mu w)\bigr)
       =(u\boxtimes^{p+q-1}_\gamma v)\boxtimes^h_{\gamma+\mu}w.
\end{equation}
Theorem~\ref{thm:exact} concerns these prescribed coefficient rules.
Even a filtered isomorphism between the two modules need not implement
either one, as we will see in Section~\ref{sec:vir}.

\subsection{The common outer quotient and the obstructions}
The part of each kernel contributed by the outer bound is always
transported correctly. Indeed, $A$ and $A^{-1}$ preserve levels and
commute with the action, so that
\[
 A\bigl(\langle F_{h-1}\mathcal U_L\rangle_R\bigr)
                =\langle F_{h-1}\mathcal U_R\rangle_R .
\]
Use $A$ to identify the two quotients
\begin{equation}\label{eq:outer}
 \mathcal U_L/\langle F_{h-1}\mathcal U_L\rangle_R
 \ \xrightarrow{\ \sim\ }\ 
 \mathcal V:=\mathcal U_R/\langle F_{h-1}\mathcal U_R\rangle_R .
\end{equation}
In particular $\mathcal V\in\mathcal C_h$. Let
$\pi_L:\mathcal V\to W_L$ and $\pi_R:\mathcal V\to W_R$ be the
projections, using left coordinates for the first. By
\eqref{eq:complete-kernels}, their kernels are the images of
$\mathcal I_L$ and $\mathcal I_R$, respectively. Define
\begin{equation}\label{eq:obstructions}
 \begin{aligned}
 \mathcal O_{L\to R}
   &=\pi_R(\ker\pi_L)
     =\frac{A(\mathcal I_L)+\mathcal D_R}{\mathcal D_R}
        \subseteq W_R,\\
 \mathcal O_{R\to L}
   &=\pi_L(\ker\pi_R)
     =\frac{A^{-1}(\mathcal I_R)+\mathcal D_L}{\mathcal D_L}
        \subseteq W_L .
 \end{aligned}
\end{equation}
Thus $\alpha$ exists precisely when $\mathcal O_{L\to R}=0$,
and $\beta$ exists precisely when $\mathcal O_{R\to L}=0$.
If $\alpha$ exists, $\pi_R=\alpha\pi_L$ and surjectivity of $\pi_L$
gives $\ker\alpha=\mathcal O_{R\to L}$. If $\beta$ exists,
$\pi_L=\beta\pi_R$ gives $\ker\beta=\mathcal O_{L\to R}$. In all cases
there are canonical filtered isomorphisms
\[
 W_L/\mathcal O_{R\to L}\ \simeq\
 \mathcal V/(\ker\pi_L+\ker\pi_R)\
 \simeq\ W_R/\mathcal O_{L\to R}.
\]
Indeed, the preimage of either obstruction under its target projection
is the sum of the kernels, and both projections are strict.

\subsection{Trilinear interpretation}
For $W\in\mathcal C_h$ consider trilinear maps
$H_{\gamma,\mu}:M\times N\times P\to W[\gamma,\mu]$ satisfying
\begin{align}
 H_{\gamma,\mu}(\partial u,v,w)&=-\gamma H_{\gamma,\mu}(u,v,w),
 \notag\\
 H_{\gamma,\mu}(u,\partial v,w)&=-\mu H_{\gamma,\mu}(u,v,w),
 \notag\\
 H_{\gamma,\mu}(u,v,\partial w)&=(\partial+\gamma+\mu)H_{\gamma,\mu}(u,v,w),
 \label{eq:trilinear-translation}\\
 a_\lambda H_{\gamma,\mu}(u,v,w)
   &= H_{\gamma+\lambda,\mu}(a_\lambda u,v,w)
        + H_{\gamma,\mu+\lambda}(u,a_\lambda v,w)
        + H_{\gamma,\mu}(u,v,a_\lambda w).
 \label{eq:trilinear-action}
\end{align}
For the coefficient $H_{(a,b)}$ of $\gamma^a\mu^b/(a!b!)$
we require
\begin{equation}\label{eq:trilinear-bound}
 H_{(a,b)}(F_iM,F_jN,F_\ell P)\subseteq F_{i+j+\ell-a-b-2}W .
\end{equation}
This bound itself forces polynomiality on every triple.

\begin{proposition}\label{prop:trilinear}
The module $\mathcal V$ represents the trilinear operations
\eqref{eq:trilinear-translation}--\eqref{eq:trilinear-bound}.
Under this identification the operations represented by $W_L$ and
$W_R$ are those whose maps out of $\mathcal V$ kill $\ker\pi_L$ and
$\ker\pi_R$, respectively. The comparison $\alpha$ exists exactly
when every operation factoring through $W_R$ also factors through
$W_L$, for all $W\in\mathcal C_h$. For $\beta$ the inclusion of the
two spaces of operations is reversed.
\end{proposition}
\begin{proof}
In right coordinates prescribe
\[
        x_a(u,x_b(v,w))\longmapsto H_{(a,b)}(u,v,w).
\]
The first two translation identities kill the outer and inner
first-input relations, and the sum of all three identities intertwines
diagonal translation. Equation~\eqref{eq:trilinear-action} is exactly
the twice iterated action \eqref{eq:raw-action}.
The filtration computation in Proposition~\ref{prop:triangular} and
\eqref{eq:trilinear-bound} make the resulting map filtered. It kills
the generated outer kernel since $F_{h-1}W=0$. Conversely, applying
a filtered $R$-map from $\mathcal V$ to the right nested series yields
these identities and recovers the map on all coefficients.
In left coordinates the series of values is $H_{\gamma,\eta-\gamma}$.
This correspondence commutes with postcomposition.

Since the projections are strict, vanishing on the indicated kernel
is equivalent to filtered factorization. If $\pi_R=\alpha\pi_L$,
each factorization through $\pi_R$ gives one through $\pi_L$.
Conversely, take $W=W_R$ and the operation of $\pi_R$ itself. Its
factorization through $\pi_L$ gives \eqref{eq:alpha}. Taking $W=W_L$
and the operation of $\pi_L$ proves the reverse assertion.
\end{proof}

The equality in \eqref{eq:exact-equality} says that the two
factorization conditions agree. To obtain \emph{all} the trilinear
operations from either iteration requires the corresponding projection
from $\mathcal V$ to be injective, as one sees by testing the identity
of $\mathcal V$. The next section gives separate hypotheses for these
two injectivity statements. Example~\ref{ex:proper} exhibits equal
nonzero kernels for $\pi_L$ and $\pi_R$.

\section{Partial comparisons and torsion}\label{sec:torsion}

For an anchored module $(p,M)$ consider the condition
\begin{equation*}\tag{D}\label{eq:D}
 \boxed{M/\C[\partial]F_pM\text{ is torsion over }\C[\partial].}
\end{equation*}
The denominator need not be stable under $R$. The quotient is one
of $\C[\partial]$-modules. Equivalently,
\begin{equation}\label{eq:D-elementwise}
 \text{for every }u\in M\text{ there exists }0\ne b\in\C[z]
       \text{ such that }b(\partial)u\in\C[\partial]F_pM.
\end{equation}
Thus the image of $F_pM$ spans $\C(\partial)\otimes_{\C[\partial]}M$
over the fraction field $\C(\partial)$. Conversely, given this
spanning condition, clearing denominators expresses a nonzero
polynomial multiple of $u$ as an element of $\C[\partial]F_pM$
up to an element of the kernel of localization. The latter is killed
by a further nonzero polynomial, proving \eqref{eq:D-elementwise}.
For a finite module one may take the product of the polynomials for
a finite generating set. None of the arguments below requires
a common choice. Condition~\eqref{eq:D} is invariant under
$\Sigma_p$ since $F_1(\Sigma_pM)=F_pM$.

\subsection{Annihilating an inner kernel}
We use two elementary facts. The first permits cancellation in a
polynomial identity even when the target has translation torsion.
The second permits testing the generators of an inner submodule
while varying the other input.

\begin{lemma}\label{lem:injectivity}
For a $\C[\partial]$-module $V$ and $0\ne b\in\C[z]$, the operators
$b(-\eta)$ and $b(\partial+\eta)$ on $V[\eta]$ are injective.
In particular a polynomial intertwining operator vanishes on
any pair having a torsion entry.
\end{lemma}
\begin{proof}
Let $b$ have degree $d$ and leading coefficient $c$. On a polynomial
of degree $k$ with leading coefficient $v\ne0$, the coefficients of
$\eta^{k+d}$ after multiplication are $(-1)^dcv$ and $cv$,
respectively. Now apply the appropriate input translation identity
to a polynomial annihilating the torsion entry.
\end{proof}

\begin{lemma}\label{lem:annihilation}
Let $X,Y,V$ be $R$-modules and let $B_\eta:X\times Y\to V[\eta]$
be a $\C$-bilinear map satisfying the two translation
identities and the intertwining identity coefficientwise, allowing
formal actions on $X,Y$. The spaces
\[
 \{x:B_\eta(x,Y)=0\}\subseteq X,\qquad
 \{y:B_\eta(X,y)=0\}\subseteq Y
\]
are $R$-submodules. If $(r,Y)$ satisfies \eqref{eq:D}, testing
$B_\eta(x,F_rY)=0$ suffices for membership in the first space.
If $(p,X)$ satisfies \eqref{eq:D}, testing $B_\eta(F_pX,y)=0$
suffices for membership in the second.
\end{lemma}
\begin{proof}
Translation stability follows from the two translation identities.
Write $B_k$ for the divided-power coefficients of $B_\eta$.
If $B_\eta(x,Y)=0$, the mode $a_{(m)}$ applied to $B_k(x,y)$ gives
\[
 0=\sum_{i=0}^m\binom mi B_{k+m-i}(a_{(i)}x,y)
\]
since $B_k(x,a_{(m)}y)=0$. For $m=0$ this kills $B_k(a_{(0)}x,y)$
for every $k,y$. Induction on $m$ kills all terms with $i<m$
and gives $B_k(a_{(m)}x,y)=0$ for every $k,y$. If $B_\eta(X,y)=0$,
the sum itself vanishes for every $x$ and the mode identity gives
$B_k(x,a_{(m)}y)=0$. These arguments use only finite sums.

If $B_\eta(x,F_rY)=0$, the second translation identity extends this
to $\C[\partial]F_rY$. For $y\in Y$ choose $b$ with
$b(\partial)y\in\C[\partial]F_rY$. Then
$b(\partial+\eta)B_\eta(x,y)=0$, and Lemma~\ref{lem:injectivity}
applies. For $B_\eta(F_pX,y)=0$, extend to $\C[\partial]F_pX$
by the first identity and use $b(-\eta)$ for a polynomial attached
to $x$.
\end{proof}

\begin{theorem}[Partial comparisons]\label{thm:partial}
For the modules in \eqref{eq:parenthesizations} the following hold.
\begin{enumerate}
\item If $P$ satisfies \eqref{eq:D}, then $\pi_L:\mathcal V\to W_L$
is an isomorphism. In particular $\alpha_{M,N,P}:W_L\to W_R$
exists and is a strict surjection.
\item If $M$ satisfies \eqref{eq:D}, then $\pi_R:\mathcal V\to W_R$
is an isomorphism. In particular $\beta_{M,N,P}:W_R\to W_L$
exists and is a strict surjection.
\end{enumerate}
If both outer factors satisfy \eqref{eq:D}, these comparisons are
inverse filtered isomorphisms and both iterations represent all the
operations of Proposition~\ref{prop:trilinear}. There is no condition
\eqref{eq:D} on $N$ and no finiteness hypothesis on any factor.
\end{theorem}
\begin{proof}
In left coordinates, $\mathcal V=T_h(\mathcal F_1(M,N),P)$ by
\eqref{eq:outer}. In its universal operator, take
$z\in F_{p+q-2}\mathcal F_1(M,N)$ and $w\in F_rP$.
The coefficient of order $k$ belongs to
\[
 F_{p+q-2+r-k-1}\mathcal V=F_{h-1-k}\mathcal V=0.
\]
If $P$ satisfies \eqref{eq:D}, Lemma~\ref{lem:annihilation} first
extends this vanishing to all $w\in P$, then to all
$z\in K_{p+q-1}(M,N)$. Thus the image of $\mathcal I_L$ in
$\mathcal V$ is zero. The strict surjection $\pi_L$ is injective,
and $\pi_R\pi_L^{-1}$ gives \eqref{eq:alpha}.

In right coordinates, $\mathcal V=T_h(M,\mathcal F_1(N,P))$.
For $u\in F_pM$ and $z\in F_{q+r-2}\mathcal F_1(N,P)$ the coefficient
of order $k$ is in $F_{p+q+r-2-k-1}\mathcal V=0$.
Under \eqref{eq:D} for $M$, the second assertion about testing in
Lemma~\ref{lem:annihilation} gives vanishing for every $u\in M$,
and the second annihilator is a submodule containing $F_{q+r-2}$.
It therefore contains $K_{q+r-1}(N,P)$. This kills the image of
$\mathcal I_R$, so $\pi_R$ is an isomorphism and $\pi_L\pi_R^{-1}$
gives \eqref{eq:beta}. The conclusion follows from the two formulas
and Proposition~\ref{prop:trilinear}.
\end{proof}

\subsection{A finite test on generators}
The torsion condition can fail. When the input filtrations are
specified by finitely many degrees, one can still test descent
on an explicit finite family in the actual iterated products.
No stability of an ungenerated lower filtration piece is required.

\begin{proposition}\label{prop:finite-test}
Suppose $M,N,P$ have degree filtrations on finite sets of
$\C[\partial]$-generators, possibly with relations. For each triple
$u,v,w$ of generators of assigned degrees $p+d,q+e,r+f$ with
$d,e,f\ge0$, put $D=d+e+f$. Let $[\,\cdot\,]_L,[\,\cdot\,]_R$
denote the images in $W_L,W_R$ of the corresponding preliminary
coefficients. Then $\mathcal O_{L\to R}$ is generated as an
$R$-submodule of $W_R$ by
\begin{equation}\label{eq:finite-test-left}
 \left[A(x_k(x_n(u,v),w))\right]_R,\qquad
 n>d+e,\qquad n+k\le D ,
\end{equation}
and $\mathcal O_{R\to L}$ is generated in $W_L$ by
\begin{equation}\label{eq:finite-test-right}
 \left[A^{-1}(x_a(u,x_b(v,w)))\right]_L,\qquad
 b>e+f,\qquad a+b\le D .
\end{equation}
All indices are nonnegative. Thus for each triple at most
$\binom{f+1}{2}$ and $\binom{d+1}{2}$ coefficient equalities,
respectively, need to be checked.
\end{proposition}
\begin{proof}
The submodule $K_{p+q-1}(M,N)$ is generated by $x_n(u,v)$ with
$n>d+e$. Indeed these coefficients belong to $F_{p+q-2}$.
Conversely, expanding the levels in
\eqref{eq:coefficient-filtration} by the assigned degrees gives a
spanning set of coefficients on $\partial^i u,\partial^j v$ with
$t\ge d+e+i+j+1$. By the translation identities each is a sum of scalar multiples of
$\partial^{j-\ell}x_{t-i-\ell}(u,v)$ with $0\le\ell\le j$,
and $t-i-\ell>d+e$. This proves the assertion without any independence
assumption. In the pair $N,P$ the same reduction gives
$t\ge e+f+i+j+1$ and $t-i-\ell>e+f$, yielding generators
$x_b(v,w)$ with $b>e+f$.

Compose the left outer operator to $\mathcal V$ with $\pi_R$.
The elements in \eqref{eq:finite-test-left} are coefficients of its values on
$K_{p+q-1}(M,N)\times P$, and hence belong to $\mathcal O_{L\to R}$.
Pass to the quotient of $W_R$ by their generated submodule.
For each indicated inner generator all coefficients against every
generator $w$ now vanish, since the missing indices $n+k>D$
were already zero by the outer bound. Sesquilinearity gives the
same conclusion against all $w\in P$. The first submodule assertion
of Lemma~\ref{lem:annihilation} extends the vanishing to the full
inner kernel. The quotient thus kills $\mathcal O_{L\to R}$.
For the reverse test compose the right outer operator with $\pi_L$
and quotient by \eqref{eq:finite-test-right}. Indices $a+b>D$
already vanish. First extend from the generators $u$ to $M$ by
the first translation identity, then use the second submodule
assertion of the lemma to kill $K_{q+r-1}(N,P)$. This proves both
generation statements. The left index pairs satisfy
$(n-d-e-1)+k\le f-1$ and the right pairs satisfy
$a+(b-e-f-1)\le d-1$, giving the counts.
\end{proof}

These are tests of equality in the quotients. Computing those
quotients can itself require closure under the modes, as the
examples of \cite[Sections~13--14]{I} illustrate. In
Section~\ref{sec:vir} the two counts will give the exact ranks of
the obstructions for a class of free modules.

\section{Closure under the tensor product}\label{sec:closure}

The torsion quotient $M/\C[\partial]F_pM$ in \eqref{eq:D} may be
nonzero. For the product of two modules satisfying \eqref{eq:D}
the corresponding quotient vanishes. In fact the products of order zero
at the two anchors determine every filtration level of the output.

\subsection{The filtration of the product}

\begin{theorem}[Generation at the anchor]\label{thm:closure}
Let $M\in\mathcal C_p$ and $N\in\mathcal C_q$ satisfy \eqref{eq:D}.
Set $s=p+q-1$, $T=T_s(M,N)$ and
\[
 V=\spanC\{u\boxtimes^s_{(0)}v:u\in F_pM,\ v\in F_qN\}.
\]
Then
\begin{equation}\label{eq:closure}
 F_{s+k}T=\sum_{j=0}^k\partial^jV\quad(k\geq0),
 \qquad T=\C[\partial]V.
\end{equation}
In particular, $F_sT=V$ and $T$ satisfies \eqref{eq:D}.
\end{theorem}

\begin{proof}
Write $I_\gamma(m,n)=m\boxtimes^s_\gamma n$. For $u\in F_pM$ and
$v\in F_qN$ the bound gives $I_\gamma(u,v)=u\boxtimes^s_{(0)}v$.
Denote this constant by $B(u,v)$. Fix $m\in F_{p+a}M$ and
$n\in F_{q+b}N$, with $a,b\geq0$. Then $I_\gamma(m,v)$,
$I_\gamma(u,n)$ and $I_\gamma(m,n)$ have degrees at most $a$, $b$
and $a+b$, respectively.

Choose nonzero polynomials $f,g\in\C[z]$ of degrees $d,e$ such that
\[
 f(\partial)m=\sum_i\partial^i u_i,\qquad
 g(\partial)n=\sum_j\partial^j v_j,\qquad
 u_i\in F_pM,\quad v_j\in F_qN.
\]
These are finite sums by \eqref{eq:D}. There is no prescribed bound
on the indices in these presentations. For every $v\in F_qN$ we have
\[
 \sum_i(-\gamma)^i B(u_i,v)= f(-\gamma)I_\gamma(m,v).
\]
Thus $B(u_i,v)=0$ for $i>d+a$. For every $u\in F_pM$ we also have
\[
 \sum_j(\partial+\gamma)^j B(u,v_j)=g(\partial+\gamma)I_\gamma(u,n).
\]
The right side has degree at most $e+b$ in $\gamma$. If any
$B(u,v_j)$ is nonzero, the one with largest such $j$ is the leading
coefficient on the left. Consequently $B(u,v_j)=0$ for $j>e+b$.
Applying both translations now gives
\begin{equation}\label{eq:bounded-expansion}
 f(-\gamma)g(\partial+\gamma)I_\gamma(m,n)
 =\sum_{\substack{0\leq i\leq d+a\\0\leq j\leq e+b}}
       (-\gamma)^i(\partial+\gamma)^j B(u_i,v_j),
\end{equation}
where absent terms are taken to be zero.

Put $V_k=\sum_{j=0}^k\partial^j V$ for $k\geq0$ and $V_k=0$ for
$k<0$. Put $D=d+e$ and write the multiplier and the universal
product in ordinary powers of $\gamma$ as
\[
 f(-\gamma)g(\partial+\gamma)=\sum_{\ell=0}^D\gamma^\ell H_\ell(\partial),
 \qquad
 I_\gamma(m,n)=\sum_{t=0}^{a+b}\gamma^t w_t .
\]
Here $\deg H_\ell\leq D-\ell$ and $H_D\in\C^\times$. The coefficient
of $\gamma^{D+t}$ on the right of \eqref{eq:bounded-expansion} lies in
$V_{a+b-t}$, since each contributing term has at most $i+j-D-t$
output derivatives. We show that $w_t\in V_{a+b-t}$ by descending
induction on $t$. In the coefficient on the left, every term apart from
$H_Dw_t$ has the form $H_{D+t-j}(\partial)w_j$ with $j>t$. By induction,
$w_j\in V_{a+b-j}$ and $\deg H_{D+t-j}\leq j-t$, so these terms also
lie in $V_{a+b-t}$. For $t=a+b$ there are no such terms. Division
by the nonzero scalar $H_D$ proves the claim, including when $T$ has
torsion.

By \eqref{eq:coefficient-filtration} and the quotient filtration,
$F_{s+k}T$ is spanned by the coefficients just considered with
$a+b-t\leq k$. Passing to divided powers only multiplies $w_t$ by
$t!$. This proves $F_{s+k}T\subseteq V_k$. The reverse inclusion
follows from $V\subseteq F_sT$ and translation compatibility.
Exhaustiveness gives the last equality in \eqref{eq:closure}.
\end{proof}

\begin{corollary}[A dimension bound]\label{cor:tight}
Under the hypotheses of Theorem~\ref{thm:closure}, suppose that $M,N$
have finite ranks $m,n$ over $\C[\partial]$, measured over
$\C(\partial)$. Then
\[
 \dim_\C F_sT\leq mn,\qquad
 \dim_\C F_{s+k}T\leq(k+1)mn\quad(k\geq0).
\]
In particular $T$ is finite without a finite generation hypothesis on $M,N$.
\end{corollary}
\begin{proof}
By \eqref{eq:D}, choose $u_1,\ldots,u_m\in F_pM$ and
$v_1,\ldots,v_n\in F_qN$ whose images are bases of the respective
localizations. For $u\in F_pM$ there is an identity
$f(\partial)u=\sum_i f_i(\partial)u_i$ with $f\ne0$ and $f,f_i\in\C[z]$. Indeed, after
clearing denominators one may multiply by an annihilator of the
resulting torsion difference. With $B$ as in the preceding proof, for every $v\in F_qN$ we have
\[
 f(-\gamma)B(u,v)=\sum_i f_i(-\gamma)B(u_i,v).
\]
Comparison at degree $\deg f$ puts $B(u,v)$ in the span of the
$B(u_i,v)$. Applying the same argument in $N\boxtimes M$ to $v$ and
using transposition, which interchanges the two inputs on constant
products, puts each $B(u_i,v)$ in the span of the $B(u_i,v_j)$.
This argument includes empty bases, in which case the span is zero.
Both bounds follow from \eqref{eq:closure}.
\end{proof}

\begin{corollary}\label{cor:closed-category}
The full subcategory of anchored modules satisfying \eqref{eq:D} is
closed under $\boxtimes$, as is its full subcategory of finite modules.
On either subcategory the maps $\alpha$ form a natural family of
isomorphisms.
\end{corollary}
\begin{proof}
Apply Theorem~\ref{thm:closure}, Proposition~\ref{prop:binary} for
finiteness, and Theorem~\ref{thm:partial} to the two outer factors of
each triple.
\end{proof}

\subsection{Two distinctions concerning torsion}

\begin{example}[Changing the filtration]\label{ex:refiltration}
Let $\Vir=\C[\partial]L$ with $[L_\lambda L]=(\partial+2\lambda)L$
and $\deg L=2$. Take the specialization $\alpha=s=w=0$, $r=1$ of
type~\textup{(ii)} in \cite[\S11.2, (11.7)--(11.8), and \S13]{I}.
This gives the free module $M$ on $x_0,x_1$ with
\[
 L_\lambda x_0=\partial x_0,\qquad
 L_\lambda x_1=(\partial+\lambda)x_1+\lambda\partial x_0 .
\]
The commutator $L_\lambda L_\mu-L_\mu L_\lambda$ on $x_0$ gives
$(\lambda-\mu)\partial x_0$. On $x_1$, subtracting the expression with
$\lambda,\mu$ exchanged from
\[
 (\partial+\lambda+\mu)
 \bigl((\partial+\lambda)x_1+\lambda\partial x_0\bigr)
   +\mu(\partial+\lambda)\partial x_0
\]
gives $(\lambda-\mu)L_{\lambda+\mu}x_1$, as required.

Use anchor zero. Assigning degrees $0,1$ to $x_0,x_1$ gives a
compatible filtration, since the modes of orders zero and one raise
degree by at most one and zero, respectively, and higher modes vanish
on these generators. The quotient in \eqref{eq:D} is free of rank one.
Instead assign degrees $0,0,1$ to the generating set
$\partial x_0,x_1,x_0$, respectively. In either construction take the
span of derivatives whose assigned degree plus derivative order does
not exceed the given level. In the second filtration the additional
formula
\[
 L_\lambda(\partial x_0)=(\partial+\lambda)\partial x_0
\]
and the two displayed actions satisfy the same mode bounds. On a
derivative of order $j$ the factor $(\partial+\lambda)^j$ increases
the allowed filtration level by $j$ minus the extra mode order.
Derivatives of $L$ contribute powers of $-\lambda$, so compatibility
holds on the whole module. With this filtration,
\[
 \widetilde F_0M=\C\partial x_0\oplus\C x_1,\qquad
 M/\C[\partial]\widetilde F_0M\simeq\C[\partial]/(\partial).
\]
Thus \eqref{eq:D} holds although the anchor level does not generate $M$
over $\C[\partial]$.
\end{example}

\begin{example}[Torsion in a product of free modules]\label{ex:output-torsion}
Let $R=\C[\partial]a$ be abelian with $\deg a=3$. Take two free
modules $M,N$ with respective bases $u,v$ and $u^*,v^*$, all in
degree one with anchor one. Prescribe the actions
\[
 a_\lambda u=\partial^2v,\qquad a_\lambda v=0,\qquad
 a_\lambda u^*=0,\qquad a_\lambda v^*=-(\partial+\lambda)^2u^* .
\]
Both modules satisfy \eqref{eq:D}. Double actions vanish. On each
basis vector the coefficient of $\lambda^j$ lies in level $3-j$,
and sesquilinearity extends this estimate to the derivatives. We claim
\begin{equation}\label{eq:torsion-product}
 M\boxtimes N\simeq \C e\oplus\C[\partial]z,\qquad
 \partial e=0,\quad a_\lambda e=a_\lambda z=0,
\end{equation}
with the filtration generated by $e,z$ in degree one.

For any filtered intertwining operator $I$ into $W\in\mathcal C_1$,
the four values on the bases are constant in $\gamma$ and lie in $F_1W$.
Suppressing $\gamma$ in these values, Jacobi gives
\[
 \begin{aligned}
 a_\lambda I(u,u^*)&=(\gamma+\lambda)^2I(v,u^*),\\
 a_\lambda I(u,v^*)&=(\gamma+\lambda)^2I(v,v^*)
                    -(\partial+\gamma+\lambda)^2I(u,u^*).
 \end{aligned}
\]
Comparing $\gamma^2$ gives $I(v,u^*)=0$ and $I(v,v^*)=I(u,u^*)$.
The linear coefficient of $\gamma$ in the second line then gives
$\partial I(u,u^*)=0$. The constant coefficients imply that $a$ kills
$I(u,u^*)$ and $I(u,v^*)$. On $(v,u^*)$ the right side of Jacobi is
zero, and on $(v,v^*)$ it is $-(\partial+\gamma+\lambda)^2 I(v,u^*)=0$.

Conversely, the matrix of values
$\left(\begin{smallmatrix}e&z\\0&e\end{smallmatrix}\right)$
in the proposed target satisfies these four identities. On derivatives
of orders $i,j$ in the two inputs the extension multiplies each value by
$(-\gamma)^i(\partial+\gamma)^j$. This gives the required filtration
bound. Both sides of Jacobi acquire the same factor
$(-\gamma)^i(\partial+\gamma+\lambda)^j$, and replacing $a$ by a
derivative multiplies them by the corresponding power of $-\lambda$.
Every $I$ therefore factors uniquely through this operator by the
filtered map sending $e,z$ to $I(u,u^*),I(u,v^*)$. This proves
\eqref{eq:torsion-product}.
\end{example}

\section{The pentagon, symmetry and the unit obstruction}\label{sec:pentagon}

The descent criterion concerns individual comparisons. We now consider
composites of comparisons and transpositions. We keep the anchor of
every product and suppress the corresponding superscript on
$\boxtimes_\gamma$.

\subsection{Coherence for defined paths}

A parenthesization of a list of factors is represented by a binary
tree with the factors at its leaves. Label the leaves by their original
positions, even when some factors coincide. A step in a path applies
$\alpha$, $\beta$ or the transposition $\tau$ to a subexpression and
tensors this map with the appropriate identities. A path is
\emph{defined} if the required maps exist at every step. In particular,
an arrow in one direction cannot be traversed backwards unless the
reverse map exists.

\begin{lemma}[Nested coefficients]\label{lem:nested-generation}
For a binary tree $T$, form the nested product of elements of its
leaves, using a separate variable $\gamma_v$ at each internal vertex
$v$. This is a polynomial whose coefficients, as the inputs vary,
generate the iterated tensor over $\C[\partial]$.
\end{lemma}
\begin{proof}
For a single leaf the assertion is immediate, and for two leaves it
is Proposition~\ref{prop:binary}. At each
subsequent vertex, apply the binary operator to the finitely many pairs
of coefficients from the children, giving a polynomial in all the
variables. The two sets of child variables are disjoint, so in
divided powers the new coefficients are exactly the products of
every order of these pairs. By induction the coefficients from
each child generate its module over $\C[\partial]$. Translations of orders $a,b$ in the inputs contribute
the factor $(-\gamma_v)^a(\partial+\gamma_v)^b$, so their coefficients
belong to the same generated submodule. This proves the induction.
\end{proof}

\begin{theorem}[Conditional coherence]\label{thm:coherence}
Any two defined paths with the same source and target parenthesizations
and the same permutation of the labelled leaves induce the same
filtered $R$-homomorphism. The comparisons along the paths need not be
invertible.
\end{theorem}
\begin{proof}
Let the leaves be labelled $1,\ldots,n$. Introduce indeterminates
$t_1,\ldots,t_n$ subject to
\begin{equation}\label{eq:leaves-sum}
 t_1+\cdots+t_n=-\partial ,
\end{equation}
where $\partial$ acts on the final output. Thus for an output module
$W$ we use $W[t_1,\ldots,t_{n-1}]$, eliminating $t_n$ by
\eqref{eq:leaves-sum}.
For a subtree $S$ write $t(S)$ for the sum of the $t_i$ over its leaves.
After forming the nested polynomial of Lemma~\ref{lem:nested-generation},
make the simultaneous substitutions
\begin{equation}\label{eq:tree-change}
 \gamma_v=t(S_{\mathrm{left}})
\end{equation}
at every internal vertex $v$ with left child $S_{\mathrm{left}}$. These
are invertible changes of variables over $\C[\partial]$. Indeed the
root sum is $-\partial$, and from the sum at a vertex and its
$\gamma_v$ we recover the sums of its left and right children as
$\gamma_v$ and the vertex sum minus $\gamma_v$. Recursion
recovers every $t_i$. The polynomial substitutions are inverse on
module-valued polynomials by composition, even for coefficients with
torsion. In particular the new coefficients still generate the
iterated tensor over $\C[\partial]$.

An application of translation to the output of a subtree $S$ before
insertion into the remaining product acts, after the substitutions,
by $-t(S)$. At the root this is \eqref{eq:leaves-sum}. If it holds at
a vertex with subtree $S$, the translations of its two inputs contribute
$-\gamma_v$ and $-t(S)+\gamma_v$ by sesquilinearity. These are precisely
the negatives of the two child sums. This proves the assertion at
every vertex.

Write $X,Y,Z$ for subtrees and their products. In a move from
$(X\boxtimes Y)\boxtimes Z$ to
$X\boxtimes(Y\boxtimes Z)$ the two source parameters are
$t(X)$ and $t(X)+t(Y)$. Formula~\eqref{eq:alpha} replaces them by
$t(X)$ and $t(Y)$. Formula~\eqref{eq:beta} reverses this change.
A transposition in $S=X\boxtimes Y$ replaces $t(X)$ by
$-t(X)-\partial_S$, where $\partial_S$ is translation on the output of
that local product. After insertion this becomes $-t(X)+t(S)=t(Y)$.
Internal parameters of the moved factors are unchanged. These
calculations apply to a step inside a larger expression by
Proposition~\ref{prop:bifunctor}. Each step commutes with final
translation, so the substitutions may be made after applying the step
to all coefficients.

It follows that a path sends the substituted source polynomial to the
substituted target polynomial with the indicated labelled inputs.
This target depends only on the parenthesization and the leaf
permutation. Equality on the generating coefficients proves the claim.
\end{proof}

\subsection{The pentagon and the two hexagons}

\begin{corollary}[Conditional pentagon]\label{thm:pentagon}
For four anchored modules $M,N,P,Q$, suppose the five comparisons in
the following formula exist. Then
\begin{equation}\label{eq:pentagon}
 \begin{aligned}
 &\alpha_{M,N,P\boxtimes Q}\circ\alpha_{M\boxtimes N,P,Q}\\
 &\quad=(1_M\boxtimes\alpha_{N,P,Q})\circ\alpha_{M,N\boxtimes P,Q}
                    \circ(\alpha_{M,N,P}\boxtimes1_Q).
 \end{aligned}
\end{equation}
\end{corollary}
\begin{proof}
Both paths preserve leaf order, so Theorem~\ref{thm:coherence} applies.
Explicitly, for $u\in M,v\in N,w\in P,z\in Q$ their common value on
$((u\boxtimes_\gamma v)\boxtimes_\eta w)\boxtimes_\zeta z$ is
\[
 u\boxtimes_\gamma
   \bigl(v\boxtimes_{\eta-\gamma}(w\boxtimes_{\zeta-\eta}z)\bigr).
\]
Indeed the first three leaf parameters are
$\gamma,\eta-\gamma,\zeta-\eta$.
\end{proof}

\begin{corollary}[Partial pentagon]\label{cor:partial-pentagon}
If $P,Q$ satisfy \eqref{eq:D}, all arrows of \eqref{eq:pentagon}
exist, are surjective and satisfy that identity. There is no condition
\eqref{eq:D} on $M,N$.
\end{corollary}
\begin{proof}
The last factors of the five comparisons are $P\boxtimes Q,Q,Q,Q,P$,
in order of appearance in \eqref{eq:pentagon}. Theorem~\ref{thm:closure} therefore gives \eqref{eq:D} for the only
composite last factor. The comparisons are surjective by
Theorem~\ref{thm:partial}, and tensoring with an identity preserves
surjections by Proposition~\ref{prop:bifunctor}. The equality
follows from Corollary~\ref{thm:pentagon}.
\end{proof}

\begin{corollary}[Conditional hexagons]\label{cor:hexagons}
For anchored modules $M,N,P$, each of the following identities
holds whenever the three comparisons in it exist.
\begin{align}
 \alpha_{N,P,M}\circ\tau_{M,N\boxtimes P}\circ\alpha_{M,N,P}
 &= (1_N\boxtimes\tau_{M,P})\circ\alpha_{N,M,P}
                      \circ(\tau_{M,N}\boxtimes1_P),\label{eq:hexalpha}\\
 \beta_{P,M,N}\circ\tau_{M\boxtimes N,P}\circ\beta_{M,N,P}
 &= (\tau_{M,P}\boxtimes1_N)\circ\beta_{M,P,N}
                      \circ(1_M\boxtimes\tau_{N,P}).\label{eq:hexbeta}
\end{align}
\end{corollary}
\begin{proof}
The leaf orders at the targets are $(N,P,M)$ and $(P,M,N)$,
respectively, on both sides. Theorem~\ref{thm:coherence} gives the
identities. For $u\in M,v\in N,w\in P$, consider the translation
terms explicitly. On $(u\boxtimes_\gamma v)\boxtimes_\eta w$ the common value
of \eqref{eq:hexalpha} is
\[
 v\boxtimes_{\eta-\gamma}(w\boxtimes_{-\eta-\partial}u).
\]
In the first transposition on the right, the translation of the inner
product acts as $-\eta$, so its new parameter is $\eta-\gamma$.
On $u\boxtimes_\gamma(v\boxtimes_\mu w)$ the common value
of \eqref{eq:hexbeta} is
\[
 (w\boxtimes_{-\gamma-\mu-\partial}u)\boxtimes_{-\mu-\partial}v .
\]
Here the initial inner translation on the right acts as
$\partial+\gamma$, so the transposed parameter is
$-\mu-\partial-\gamma$. In both displays the parameters containing
$\partial$ are substituted after composition and act on the final
output.
\end{proof}

\begin{corollary}\label{cor:semimonoidal}
The full subcategory of anchored modules satisfying \eqref{eq:D} is
symmetric semimonoidal, and the same holds for its finite part.
\end{corollary}
\begin{proof}
By Corollary~\ref{cor:closed-category} there is a natural associator
with inverse $\beta$. The pentagon follows from
Corollary~\ref{thm:pentagon}. The natural involutive transposition of
Proposition~\ref{prop:transpose} satisfies both hexagons by
Corollary~\ref{cor:hexagons}. This gives all the stated structure,
without a unit axiom.
\end{proof}

\subsection{Universal operations of higher arity}

We next give conditions under which the universal operations at the vertices
of a tree compose to a universal operation on its leaves. For $n\ge2$ take anchored modules
$(p_i,M_i)$, $1\le i\le n$, and put
\[
 h_j=p_1+\cdots+p_j-j+1\qquad(1\le j\le n).
\]
Let $W\in\mathcal C_{h_n}$. Use the independent variables
$\mathbf t=(t_1,\ldots,t_{n-1})$ of \eqref{eq:leaves-sum}.
A \emph{bounded $n$-linear operation} is a multilinear map
\[
 H_{\mathbf t}:M_1\times\cdots\times M_n
                    \longrightarrow W[t_1,\ldots,t_{n-1}]
\]
with the following properties. For a tuple $\mathbf u$ write
$\mathbf u[i:v]$ for the tuple with entry $i$ replaced by $v$.
Translation in entry $i$ acts by $-t_i$, including
$-t_n=\partial+\sum_{i<n}t_i$. For $a\in R$, with $\mathbf e_i$ the
$i$th coordinate vector, require
\[
 a_\lambda H_{\mathbf t}(\mathbf u)
   =\sum_{i=1}^{n-1} H_{\mathbf t+\lambda\mathbf e_i}
                        (\mathbf u[i:a_\lambda u_i])
       +H_{\mathbf t}(\mathbf u[n:a_\lambda u_n]).
\]
For $u_i\in F_{k_i}M_i$, every coefficient of total order $b$ must
belong to $F_{k_1+\cdots+k_n-b-n+1}W$.
For $n=3$ these are the operations of Proposition~\ref{prop:trilinear}.

Keep the leaves in the order $1,\ldots,n$ from left to right. For a tree $B$ let $W_B$ be its iterated
product, and $\mathcal U_B$ the result of replacing every product
by $\mathcal F_1$. A single leaf gives its original module in both
conventions. For any subtree $S$ let $h(S)=1+\sum_{i\in S}(p_i-1)$,
where the sum is over its leaves, and set
\[
 \mathcal V_S=\mathcal U_S/\langle F_{h(S)-1}\mathcal U_S\rangle_R.
\]
By a proper internal subtree we mean the full subtree rooted at
an internal vertex other than the root.

\begin{proposition}\label{prop:tree-quotient}
All the $\mathcal V_B$ for a fixed ordered list represent the bounded
$n$-linear operations. Identify them via their universal operations
and denote the common module by $\mathcal V_n$. The nested polynomial
in leaf coordinates defines a strict surjection $q_B:\mathcal V_n\to W_B$.
For two trees $B,B'$ a map carrying one nested polynomial to the
other exists exactly when $\ker q_B\subseteq\ker q_{B'}$. It is an
isomorphism exactly when the kernels are equal.
\end{proposition}
\begin{proof}
Attach a variable $\gamma_v$ to each internal vertex. Before imposing
translation relations, a coefficient has $n-1$ independent indices
and is multilinear in the inputs. At $v$ the relation prescribes
multiplication by $-\gamma_v$ for the sum of the translations of the
leaves of its left child. These are all the relations. Indeed, forming
$\mathcal F_0$ at each vertex tensors the two child quotients and a
polynomial space over $\C$, imposing the two sets of relations from
the children for all new indices. Passing to $\mathcal F_1$ adds just
the stated first-input relation.

Under \eqref{eq:tree-change} no left child contains the last leaf.
The change is therefore linear over $\C$ in the independent variables
$t_1,\ldots,t_{n-1}$. To recover $t_i$ for $i<n$, take the lowest common ancestor $v$
of $i$ and $n$. Its left child contains $i$ and has known sum
$\gamma_v$. Descend from that child to $i$, recovering the two child
sums at each step by subtraction as in Theorem~\ref{thm:coherence}. This also gives a
linear inverse. The relations and diagonal translation give exactly
the prescribed multipliers $-t_i$. By \eqref{eq:raw-action}, an action
on entry $i$ shifts $\gamma_v$ by $\lambda$ precisely when $i$
belongs to the left child of $v$. This shifts $t_i$ alone for $i<n$
and no independent variable for $i=n$.

Repeated use of \eqref{eq:coefficient-filtration} gives the assigned
level $\sum_i k_i-b-n+1$ in either coordinate system, since the
change preserves total order. Thus sending the coefficients of the nested series in the
$\mathbf t$-coordinates to the corresponding coefficients of $H$ defines a filtered $R$-map
$\mathcal U_B\to W$. It kills the generated lower level because
$F_{h_n-1}W=0$. Conversely a filtered $R$-map from $\mathcal V_B$
gives all the stated identities and the bound forces polynomiality.
These correspondences are inverse on the spanning coefficients
and natural in $W$. Applying them to the universal operations gives
the identifications between the $\mathcal V_B$.

The projection from $\mathcal U_B$ to $W_B$ is strict. Inductively,
coefficients with inputs in specified levels in both children lift
to coefficients in the same levels, and the final quotient at each
vertex has the image filtration. Since $W_B$ has zero level $h_n-1$,
the projection factors through $\mathcal V_n$, giving $q_B$.
The remaining statements follow by factoring $q_{B'}$ through $q_B$
and lifting in each level. They concern a direct comparison and do
not require a path of elementary comparisons.
\end{proof}

\begin{theorem}\label{thm:arity}
Suppose that for every proper internal subtree $S$ of $B$, every
leaf outside $S$ satisfies \eqref{eq:D}. Then $q_B$ is an isomorphism.
In particular, the fully left-associated product represents all
bounded $n$-linear operations if $M_3,\ldots,M_n$ satisfy
\eqref{eq:D}. If all factors satisfy \eqref{eq:D}, every
parenthesization represents these operations.
\end{theorem}
\begin{proof}
We first treat a root with a leaf on the right and a subtree $S$
on the left. Write $P$ for the leaf with anchor $r$ and assume
\eqref{eq:D} for $P$. For $h=h(S)+r-1$ we have
\[
 \mathcal V_B=T_h(\mathcal U_S,P)\simeq T_h(\mathcal V_S,P).
\]
Indeed the universal operator into $\mathcal V_B$ on
$F_{h(S)-1}\mathcal U_S\times F_rP$ has coefficient of order $k$
in $F_{h-1-k}\mathcal V_B=0$. Lemma~\ref{lem:annihilation} gives
vanishing on the kernel of $\mathcal U_S\to\mathcal V_S$ against all
of $P$. The resulting operator on the quotient is filtered by
strictness of that projection. Proposition~\ref{prop:binary} gives a
map from the displayed right side to $\mathcal V_B$. Precomposing
the universal operator of the right side with the projection in the
first variable gives the opposite map. Both composites fix the
universal coefficients. With the leaf on the left the estimate is
$F_{r+h(S)-1-k-1}\mathcal V_B=0$ on
$F_rP\times F_{h(S)-1}\mathcal U_S$. The second annihilator in
Lemma~\ref{lem:annihilation} gives factorization in the second
variable, and precomposition there gives the inverse.

For two leaves the claim is the binary construction. Successive
applications with a right leaf prove the fully left-associated case.
If all leaves satisfy \eqref{eq:D}, closure and
Theorem~\ref{thm:partial} give isomorphisms at every rotation.
Any tree can be reduced to the fully left-associated tree by applying
$X\boxtimes(Y\boxtimes Z)\to(X\boxtimes Y)\boxtimes Z$ at the root
until the right child is a leaf, then recursing on the left child.
Each root step strictly decreases the size of the right child.
The proof of Theorem~\ref{thm:coherence} shows that the isomorphism
identifies the nested polynomials in leaf coordinates. Thus $q_B$
is invertible in this case as well.

Finally, argue by induction on the number of leaves under the stated
subtree condition. If both root children are internal, applying the
condition to each child shows that all leaves satisfy \eqref{eq:D}.
If exactly one child is internal, the other is a leaf satisfying
\eqref{eq:D}, and the internal child inherits the subtree condition.
The factorization at the start of the proof and the induction
hypothesis identify $q_B$ with an isomorphism on the universal
coefficients.
\end{proof}

\subsection{The unit obstruction and current modules}

\begin{proposition}\label{prop:no-unit}
There is no left or right unit on the full category of anchored
modules, on the subcategory satisfying \eqref{eq:D}, or on the finite
part of either category.
\end{proposition}
\begin{proof}
If $b(\partial)u=0$ with $b\ne0$, a polynomial intertwining operator
with $u$ in its first input is killed by $b(-\gamma)$, and with $u$
in its second input by $b(\partial+\gamma)$. Both values vanish by
Lemma~\ref{lem:injectivity}. In particular the nonzero trivial
one-dimensional module with zero translation, placed in degree one
with anchor one, has zero tensor product with every object on both sides.
It belongs to all four categories.
\end{proof}

There is a further obstruction even when the unit maps are tested only
on free modules. Fix any candidate $E$ and consider two trivial
$R$-modules $X=\C[\partial]x$ and $Y=\C[\partial]y$ with anchor one.
Give $Y$ the basis filtration with $y$ in degree one. Give $X$ the
degree filtration on the two generators $x,\partial x$, both assigned
degree one. Thus $F_0X=0$ and $F_kX$ is spanned by
$x,\partial x,\ldots,\partial^kx$ for $k\ge1$. Both modules satisfy
\eqref{eq:D}. The maps $f,g:Y\to X$ given by $f(y)=x$ and
$g(y)=\partial x$ preserve the filtrations and are $R$-linear.
Suppose there were isomorphisms $\ell_U:E\boxtimes U\to U$ in the
ambient category for $U=X,Y$, natural for these maps. Since
$g=\partial f$, naturality would give, for all $e\in E$,
\[
 \ell_X(e\boxtimes_\gamma\partial x)
   =g\bigl(\ell_Y(e\boxtimes_\gamma y)\bigr)
   =\partial\,\ell_X(e\boxtimes_\gamma x).
\]
The left side is $(\partial+\gamma)\ell_X(e\boxtimes_\gamma x)$.
Thus $\ell_X(e\boxtimes_\gamma x)=0$, and sesquilinearity and
coefficient generation imply $\ell_X=0$. This is impossible. Transposition rules out a natural right unit
on these test objects as well. In fact, for every $M$ satisfying
\eqref{eq:D} one has $X\boxtimes M=0$. For $v$ at the anchor of $M$,
both $x\boxtimes_\gamma v$ and $\partial x\boxtimes_\gamma v$ are
constant. The latter is $-\gamma$ times the former, so both vanish.
Theorem~\ref{thm:closure} gives the assertion. This argument does
not require free modules to be closed under the tensor product.

\begin{proposition}[Normalized current modules]\label{prop:currents}
Let $\mathfrak g$ be a finite-dimensional Lie algebra,
$R=\Cur\mathfrak g=\C[\partial]\otimes\mathfrak g$ with
$[a_\lambda b]=[a,b]$ on $\mathfrak g$. Give $\mathfrak g$ degree
one. For a finite-dimensional $\mathfrak g$-module $U$ put
$\Cur U=\C[\partial]\otimes U$ with $a_\lambda u=au$ on generators,
$U$ in degree one and anchor one. The full subcategory of anchored
modules isomorphic to these objects is symmetric monoidal with unit
$\Cur\C$ for the trivial representation $\C$. It is equivalent as a
symmetric monoidal category to the category of finite-dimensional
$\mathfrak g$-modules.
\end{proposition}
\begin{proof}
The identities for the current algebra and its modules on generators
are the Lie algebra and representation identities. The only possibly
nonzero mode there is the zeroth, with output in degree one, so
sesquilinearity gives compatible filtrations. Every morphism between normalized representatives
$\Cur U,\Cur V$ restricts in level one to a
$\mathfrak g$-map. Conversely every such map extends uniquely by
$\C[\partial]$-linearity to a filtered $R$-homomorphism.

For two such representations $U,V$, there is a natural identification
as in \cite[Section~9]{I},
\[
 \Cur U\boxtimes\Cur V\simeq\Cur(U\otimes V),\qquad
 u\boxtimes_\gamma v\longmapsto u\otimes v.
\]
Indeed the bound forces constant values in level one on $U\times V$.
Jacobi for $a\in\mathfrak g$ requires
$a_\lambda I(u,v)=I(au,v)+I(u,av)$. These data specify a filtered
$R$-map from the indicated current module with the diagonal action.
Indeed the identity gives equivariance on the generators and
sesquilinearity extends the pairing on derivatives by
$(-\gamma)^i(\partial+\gamma)^j$ in orders $i,j$, respecting the bound
and Jacobi. This gives the asserted identification by universality.

On constant products the associator and transposition are ordinary
reassociation and interchange. The identifications
$\C\otimes U\simeq U\simeq U\otimes\C$ therefore give natural unit maps,
and both sides of the triangle send $(u\otimes c)\otimes v$ to
$cu\otimes v$. These identities extend over $\C[\partial]$. Transport
the unit maps to each isomorphic object along any isomorphism to a
normalized representative. Two choices differ by an isomorphism
between normalized current modules, which extends a $\mathfrak g$-isomorphism.
Naturality there proves independence of the choice and naturality on
the full subcategory. The morphism description and essential
surjectivity give the equivalence.
\end{proof}

\section{Virasoro modules and the limits of associativity}\label{sec:vir}

For the Virasoro conformal algebra
\[
 \Vir=\C[\partial]L,\qquad [L_\lambda L]=(\partial+2\lambda)L,
 \qquad \deg L=2,
\]
compatibility gives $L_{(n)}F_iM\subseteq F_{i+1-n}M$. Thus only the
zero mode of $L$ can raise the filtration level. We first exploit this fact to
compute both obstructions in \eqref{eq:obstructions}. Later we use
quotients to detect nonzero obstructions even when the zero mode
imposes additional relations.

\subsection{Free modules and the zero mode}

All ranks below are over $\C[\partial]$. For a basis filtration,
the \emph{excess} of a basis vector is its degree minus the anchor.
On a filtered $\Vir$-module $M$ put $E_M=L_{(0)}-\partial$. This
operator is $\C[\partial]$-linear by sesquilinearity. We consider
the condition
\begin{equation}\label{eq:vir-E}
             E_M F_iM\subseteq F_iM\qquad(i\in\Z).
\end{equation}
It holds in particular when $L_{(0)}$ is translation plus a scalar.
Let $\mathcal B$ be the full subcategory of finite free anchored
$\Vir$-modules with basis filtrations satisfying \eqref{eq:vir-E}.
It includes the zero module.

For conformal inputs, the kernel formula in the next lemma follows
from \cite[Lemma~10.4]{I}, where $D_Y$ denotes our $E_Y$.
Indeed, for $Y=\mathcal F_1(M,N)$, once $E_Y$ preserves the filtration,
$\C[\partial,E_Y]F_{h-1}Y=\C[\partial]F_{h-1}Y$.
We include the proof for inputs with formal actions, as required
for iteration.

\begin{lemma}\label{lem:vir-kernel}
If $M,N$ satisfy \eqref{eq:vir-E}, then $\mathcal F_1(M,N)$ and
$T_h(M,N)$ satisfy it as well, and
\begin{equation}\label{eq:vir-raw-kernel}
 K_h(M,N)=\C[\partial]F_{h-1}\mathcal F_1(M,N)
 \qquad(h\in\Z).
\end{equation}
If in addition $M,N$ have anchors $p,q$ and basis filtrations with bases
$(u_i),(v_j)$ of excesses $d_i,e_j$, then $M\boxtimes N$ has a
basis filtration with free basis
\begin{equation}\label{eq:vir-basis}
 u_i\boxtimes^{p+q-1}_{(n)}v_j,\qquad
 0\le n\le d_i+e_j,\qquad \text{of excess }d_i+e_j-n.
\end{equation}
In particular $\mathcal B$ is closed under $\boxtimes$.
\end{lemma}

\begin{proof}
By \eqref{eq:coefficient-action} and diagonal translation,
\[
 E_{\mathcal F_1(M,N)}x_n(u,v)=x_n(E_Mu,v)+x_n(u,E_Nv).
\]
Thus \eqref{eq:coefficient-filtration} gives \eqref{eq:vir-E}
on the preliminary module. The condition passes to the quotient
since the projection commutes with $L_{(0)}$ and translation and
the filtration is the image filtration. The positive modes of $L$
preserve $F_{h-1}\mathcal F_1$, and $L_{(0)}=\partial+E_{\mathcal F_1}$
preserves its $\C[\partial]$-span. For $n\ge1$ use
$L_{(n)}\partial z=\partial L_{(n)}z+nL_{(n-1)}z$ to induct on the
number of derivatives, simultaneously for all modes. This proves
stability of the span under every mode of $L$, hence also of its
derivatives. It follows that \eqref{eq:vir-raw-kernel} holds. For
$h=p+q-1$, Lemma~\ref{lem:normal} identifies this span with the direct
sum of the free summands indexed by $n>d_i+e_j$. The complementary
summands give \eqref{eq:vir-basis}, including its filtration.
The proof of \eqref{eq:vir-raw-kernel} uses only coefficient identities,
so it applies also to preliminary inputs.
\end{proof}

We use the rank-one modules of \cite[Example~2.2]{CK}, written
in the notation of Part~I as $M_{\Delta,\alpha}=\C[\partial]u$ with
$L_\lambda u=(\partial+\alpha+\Delta\lambda)u$. For $z=\partial+\alpha$,
the identity
\[
 (z+\lambda+\Delta\mu)(z+\Delta\lambda)
 -(z+\mu+\Delta\lambda)(z+\Delta\mu)
 =(\lambda-\mu)(z+\Delta(\lambda+\mu))
\]
verifies Jacobi. This calculation works for all $\Delta,\alpha\in\C$,
including $\Delta=0$. We make no irreducibility assumption.
The mode bounds on $u$ hold in any assigned degree and extend
by sesquilinearity to its derivatives. In particular $E_{M_{\Delta,\alpha}}$
is the scalar $\alpha$. Give $M_{1,0}$ anchor one and its generator
$a$ degree one.

\begin{proposition}[A rank test for the zero mode]\label{prop:vir-rank-test}
Let $M$ be a finite free anchored $\Vir$-module with basis filtration
of excesses $d_i$. Then
\begin{equation}\label{eq:vir-rank-test}
 \rank(M\boxtimes M_{1,0})\le \sum_i(d_i+1),
\end{equation}
with equality if and only if $M$ satisfies \eqref{eq:vir-E}.
\end{proposition}
\begin{proof}
Write $p$ for the anchor of $M$ and $(u_i)$ for its basis. Set
\[
 G=\C[\partial]F_{p-1}\mathcal F_1(M,M_{1,0}).
\]
By Lemma~\ref{lem:normal} the preliminary module modulo $G$ is
free on the classes of $x_n(u_i,a)$ with $0\le n\le d_i$. Since $G\subseteq K_p(M,M_{1,0})$,
this proves the bound. Lemma~\ref{lem:vir-kernel} gives equality
under \eqref{eq:vir-E}.

If \eqref{eq:vir-E} fails, it fails on some $u_i$ by
$\C[\partial]$-linearity and the basis filtration. Set $n=d_i+1$
and write $E_Mu_i=\sum_{j,r}c_{jr}\partial^r u_j$. Compatibility
implies $d_j+r\le n$ whenever $c_{jr}\ne0$, with equality for at
least one such term by failure of \eqref{eq:vir-E}.
Now $x_n(u_i,a)\in G$, so $L_{(0)}x_n(u_i,a)\in K_p(M,M_{1,0})$.
Since $E_{M_{1,0}}=0$, we have
\[
 L_{(0)}x_n(u_i,a)
 \equiv x_n(E_Mu_i,a)
 \equiv\sum_{d_j+r=n}c_{jr}(-1)^r\frac{n!}{d_j!}x_{d_j}(u_j,a)
 \pmod G .
\]
Indeed, terms with $d_j+r<n$ have index $n-r>d_j$ after
\eqref{eq:coefficient-first}. The surviving classes are independent,
as $j$ determines $r$ in the sum. Hence $K_p(M,M_{1,0})/G$ is a
nonzero submodule of a free module and has positive rank. This gives
strict inequality in \eqref{eq:vir-rank-test}.
\end{proof}

For inputs $u,v,w$ write
\[
 \ell_{nk}=x_k(x_n(u,v),w),\qquad
 r_{ab}=x_a(u,x_b(v,w)).
\]
We use these symbols for the preliminary coefficients and for their
images in the quotients. All coefficient indices are nonnegative.

\begin{theorem}[The two obstructions for a triple]\label{thm:defect}
Let $M,N,P$ be nonzero objects of $\mathcal B$.
For each triple of basis vectors
$u,v,w$ let $d,e,f$ be their respective excesses and put $D=d+e+f$.
With sums over all such triples,
\begin{equation}\label{eq:defect-ranks}
 \begin{aligned}
 \rank W_L&=\sum_{u,v,w}\left(\binom{D+2}{2}-\binom{f+1}{2}\right),
 &\rank\mathcal O_{L\to R}&=\sum_{u,v,w}\binom{f+1}{2},\\
 \rank W_R&=\sum_{u,v,w}\left(\binom{D+2}{2}-\binom{d+1}{2}\right),
 &\rank\mathcal O_{R\to L}&=\sum_{u,v,w}\binom{d+1}{2}.
 \end{aligned}
\end{equation}
Both iterated tensors are free. Each obstruction is a direct summand
of its target as a $\C[\partial]$-module. In particular,
\begin{equation}\label{eq:vir-directions}
 \begin{aligned}
 \text{the comparison }W_L\longrightarrow W_R\text{ exists}
   &\iff P\text{ satisfies \eqref{eq:D}},\\
 \text{the comparison }W_R\longrightarrow W_L\text{ exists}
   &\iff M\text{ satisfies \eqref{eq:D}}.
 \end{aligned}
\end{equation}
\end{theorem}

\begin{proof}
Fix $u,v,w$. First impose only the outer bound,
identifying the two resulting quotients by $A$. By
Lemmas~\ref{lem:normal} and~\ref{lem:vir-kernel}, the resulting module
$\mathcal V$ has a free basis in either set of coordinates, given for
each triple by $n+k\le D$ or $a+b\le D$. Indeed, the two inner
preliminary modules are free with the assigned coefficient degrees
and satisfy \eqref{eq:vir-E}. A nested coefficient of total index $t$
has degree $h+D-t$, where $h$ is the final anchor.

Imposing the inner bound as well gives, by two applications of
\eqref{eq:vir-basis}, the free bases
\begin{equation}\label{eq:vir-two-bases}
 \begin{array}{lll}
 W_L: & \ell_{nk}, & n+k\le D,\quad n\le d+e,\\
 W_R: & r_{ab}, & a+b\le D,\quad b\le e+f.
 \end{array}
\end{equation}
Of the $\binom{D+2}{2}$ pairs on each side, the first bound on the inner
index removes $\binom{f+1}{2}$ pairs on the left, and the second
removes $\binom{d+1}{2}$ on the right. For example, the deleted left
indices satisfy $(n-d-e-1)+k\le f-1$ with both summands nonnegative.

The kernel of $\mathcal V\to W_L$ is freely spanned in left
coordinates by the deleted $\ell_{nk}$. Its image in $W_R$ is
$\mathcal O_{L\to R}$. By \eqref{eq:A} this obstruction is spanned by
\begin{equation}\label{eq:vir-forward-obstructions}
 \sum_{j=0}^n(-1)^j\binom nj r_{n-j,k+j},
 \qquad d+e<n,\qquad n+k\le D,
\end{equation}
where out-of-range terms in \eqref{eq:vir-two-bases} are zero.
The term $r_{n,k}$ survives since $k\le f-1$. All other terms have
smaller first index at the same total index. Thus replacing each
$r_{n,k}$ so indexed by \eqref{eq:vir-forward-obstructions} gives
a unitriangular change of basis in $W_R$.

In the opposite direction, \eqref{eq:Ainverse} gives a spanning
family for $\mathcal O_{R\to L}$ in $W_L$ consisting of the vectors
\begin{equation}\label{eq:vir-reverse-obstructions}
 \sum_{j=0}^a\binom aj\ell_{a-j,b+j},
 \qquad e+f<b,\qquad a+b\le D .
\end{equation}
Here $a\le d-1$, so every term survives. Again the term with the largest
first index is $\ell_{a,b}$ with coefficient one. The same basis
replacement, in order of increasing first index at each total index,
proves independence and the direct summand assertion on this side.
The changes of basis preserve the triple of input vectors, so these
calculations combine by direct sum. They also prove that the two
inner kernels in $\mathcal V$ intersect trivially, since the projection
to $W_R$ is injective on the kernel of $\mathcal V\to W_L$.

This proves all four ranks. For a basis filtration the quotient in
\eqref{eq:D} is free on the basis vectors of positive excess. It is
torsion precisely when all excesses vanish. Since all three inputs
are nonzero, the two obstruction ranks in \eqref{eq:defect-ranks}
now give \eqref{eq:vir-directions} by Theorem~\ref{thm:exact}.
\end{proof}

\subsection{Ranks four and seven, and an equal-rank obstruction}

Let $X=\C[\partial]x_0\oplus\C[\partial]x_1$ have the action and degrees
\begin{equation}\label{eq:X-module}
 \begin{aligned}
 L_\lambda x_0&=(\partial+\lambda)x_0, &\deg x_0&=1,\\
 L_\lambda x_1&=(\partial+3\lambda)x_1+
               \lambda^2(2\partial+\lambda)x_0, &\deg x_1&=3 .
 \end{aligned}
\end{equation}
This is the extension of type \textup{(iii)} in \cite[\S11]{I} with
$\bar\Delta=1$ and $\alpha=0$, shifted to anchor one. We verify the
actions and filtration bounds for this family in
Section~\ref{subsec:ckw-desc} below. Both zero modes act as $\partial$.
We use anchor one for both modules, so every product here has bound one.

\begin{proposition}\label{thm:counterexample}
For the triple $(M_{1,0},M_{1,0},X)$ the left and right ranks are
four and seven, respectively. The forward comparison fails to descend,
and the reverse comparison has free kernel of rank three.
\end{proposition}

\begin{proof}
Write $c=a\boxtimes^1_{(0)}a$. By \eqref{eq:vir-two-bases} the left
basis consists of $c\boxtimes^1_{(0)}x_0$ and
$c\boxtimes^1_{(k)}x_1$ for $0\le k\le2$. The right basis consists of
$a\boxtimes^1_{(0)}(a\boxtimes^1_{(0)}x_0)$ and
\[
 C_{ij}=a\boxtimes^1_{(i)}(a\boxtimes^1_{(j)}x_1),
 \qquad i,j\ge0,\quad i+j\le2.
\]
For $(u,v,w)=(a,a,x_1)$ the class of $\ell_{1,0}$ is zero in $W_L$,
whereas $A(\ell_{1,0})$ has nonzero image $C_{10}-C_{01}$ in $W_R$.
The reverse comparison exists by \eqref{eq:vir-directions}. In
\eqref{eq:Ainverse} only the term with inner index zero survives on
the left. Hence the reverse comparison sends $C_{ij}$ to
$c\boxtimes^1_{(i+j)}x_1$ and identifies the two generators from
$x_0$. Grouping the $C_{ij}$ by $i+j$ gives the kernel basis
\begin{equation}\label{eq:rank-three-kernel}
 C_{10}-C_{01},\qquad C_{20}-C_{11},\qquad C_{11}-C_{02}.
\end{equation}
Indeed, on each group the coefficients of a kernel vector must sum to
zero, and the consecutive differences form a basis of this relation
space over $\C[\partial]$.
\end{proof}

For comparison, the excess lists of $M_{1,0}$ and $X$ are $(0)$ and
$(0,2)$. Summing \eqref{eq:defect-ranks} gives
\begin{equation}\label{eq:4-7}
\begin{array}{c|cc|cc}
 (M,N,P)&\rank W_L&\rank W_R&
 \rank\mathcal O_{L\to R}&\rank\mathcal O_{R\to L}\\ \hline
 (M_{1,0},M_{1,0},X)&4&7&3&0\\
 (X,M_{1,0},M_{1,0})&7&4&0&3\\
 (M_{1,0},X,M_{1,0})&7&7&0&0\\
 (X,M_{1,0},X)&22&22&6&6
\end{array}
\end{equation}
The two unequal ranks in the first row preclude any isomorphism, even
after forgetting the filtration. The first two rows together exclude
either global orientation of the canonical comparisons. In the third
row the canonical associator exists although the middle factor fails
\eqref{eq:D}. In the last row, the four triples of basis vectors
contribute $1,3,6,12$ on the left and $1,6,3,12$ on the right, in
lexicographic order of the two $X$-indices. Neither comparison descends.
There is nevertheless a filtered $\Vir$-isomorphism
\[
 (X\boxtimes M_{1,0})\boxtimes X
 \xrightarrow{\ \tau\ } X\boxtimes(X\boxtimes M_{1,0})
 \xrightarrow{\ 1_X\boxtimes\tau\ } X\boxtimes(M_{1,0}\boxtimes X).
\]
Indeed, both arrows are isomorphisms by
Propositions~\ref{prop:bifunctor} and~\ref{prop:transpose}.
Their composite reverses the order of the input vectors.
The prescribed reassociation preserves that order.

\subsection{A fourth tensor power and the largest associative subcategory}

For a single object $U$ of $\mathcal B$, transposition always identifies
the two third powers, as in the last row of \eqref{eq:4-7}. At the
fourth power, ranks alone detect every positive excess.

\begin{theorem}[Fourth tensor power]\label{thm:fourth}
Let $U\in\mathcal B$ have rank $n$ and basis excesses
$d_1,\ldots,d_n$. Put $T=U\boxtimes U$. Then
\begin{equation}\label{eq:fourth-defect}
 \rank\bigl(U\boxtimes(U\boxtimes T)\bigr)-\rank(T\boxtimes T)
 = n^3\sum_{i=1}^n\frac{d_i(d_i+1)(2d_i+1)}6 .
\end{equation}
Consequently these two fourth powers are isomorphic as unfiltered
$\C[\partial]$-modules if and only if $U$ satisfies \eqref{eq:D}.
In this case the prescribed comparison is a filtered $\Vir$-isomorphism.
\end{theorem}

\begin{proof}
The zero module is immediate. For any nonzero object $U$ as above,
write $s(U)=\sum_i d_i$ and $b(U)=\sum_i\binom{d_i+1}{2}$. These sums
depend only on the filtered module with its anchor. Indeed, the
number of basis vectors of excess at most $j$ is
$\dim F_{p+j}U-\dim F_{p+j-1}U$ for anchor $p$. By
\eqref{eq:vir-basis} each ordered pair $(i,j)$ contributes once
each excess from $0$ to $d_i+d_j$ in $T$. Hence
\[
 \rank T=n^2+2ns(U),\qquad
 b(T)=\sum_{i,j}\binom{d_i+d_j+2}{3}.
\]
Here we summed $\binom{k+1}{2}$ over the stated interval. For
nonnegative integers $x,y$ the identity
\[
 \binom{x+y+2}{3}
 =\binom{x+2}{3}+\binom{y+2}{3}
   +y\binom{x+1}{2}+x\binom{y+1}{2}
\]
gives $b(T)=2n\sum_i\binom{d_i+2}{3}+2s(U)b(U)$. Apply
\eqref{eq:defect-ranks} to $(U,U,T)$ and subtract. The common
terms cancel, giving
\[
 \begin{aligned}
 \rank W_R-\rank W_L
 &= n^2 b(T)-n(\rank T)b(U)\\
 &=n^3\sum_i\left(2\binom{d_i+2}{3}-\binom{d_i+1}{2}\right).
 \end{aligned}
\]
Expanding gives \eqref{eq:fourth-defect}. Each summand is the sum
of the squares of $1,\ldots,d_i$, so equality of ranks forces all
$d_i=0$. Conversely, in that case every excess of $T$ is also zero.
Equation~\eqref{eq:vir-directions} gives both comparisons, which are
inverse isomorphisms.
\end{proof}

\begin{corollary}\label{cor:relative-maximality}
Within $\mathcal B$, the full subcategory $\mathcal B_{\mathrm D}$
on the objects satisfying \eqref{eq:D} is the largest full subcategory
closed under $\boxtimes$ on which the tensor product admits a natural
associativity isomorphism satisfying the pentagon. This maximality holds
even if one allows arbitrary associators.
\end{corollary}

\begin{proof}
Closure follows from \eqref{eq:vir-basis}. On this subcategory
Theorem~\ref{thm:partial} gives the natural associator and
Corollary~\ref{thm:pentagon} gives its pentagon. Conversely, any
tensor-closed subcategory containing $U$ also contains $T=U\boxtimes U$.
An associator for the triple $(U,U,T)$ would identify the two modules
in \eqref{eq:fourth-defect}. Theorem~\ref{thm:fourth} forces $U$
to satisfy \eqref{eq:D}.
\end{proof}

\begin{proposition}[The Virasoro unit]\label{prop:vir-unit}
With the canonical comparisons and transposition, $\mathcal B_{\mathrm D}$
is symmetric monoidal with unit $M_{1,0}$ of anchor one.
\end{proposition}
\begin{proof}
The symmetric semimonoidal structure restricts by
Corollaries~\ref{cor:semimonoidal} and~\ref{cor:relative-maximality}.
For $U\in\mathcal B_{\mathrm D}$ of anchor $p$, put $U_0=F_pU$.
All basis excesses vanish, so $U=\C[\partial]\otimes U_0$ via
translation. Both $E_U$ and $L_{(1)}$ preserve $U_0$, by
\eqref{eq:vir-E} and the mode bound. With $B_U=L_{(1)}|_{U_0}$,
the vanishing of higher modes on $U_0$ gives
\[
 L_\lambda u=\partial u+E_Uu+\lambda B_Uu\qquad(u\in U_0).
\]
For another such module $V$, the constant products on $U_0\times V_0$
identify $(U\boxtimes V)_0$ with $U_0\otimes V_0$ by
\eqref{eq:vir-basis}. The action on $u\otimes v$ is
\[
 \begin{aligned}
 L_\lambda(u\otimes v)
 &=\partial(u\otimes v)+(E_Uu)\otimes v+u\otimes(E_Vv)\\
 &\quad+\lambda\bigl((B_Uu)\otimes v+u\otimes(B_Vv)-u\otimes v\bigr).
 \end{aligned}
\]
Indeed, in \eqref{eq:intertwiner-jacobi} the translations on the two
inputs contribute $-(\gamma+\lambda)$ and $\partial+\gamma$.
On the anchor level of $M_{1,0}$ the operators $E_{M_{1,0}}$ and
$B_{M_{1,0}}$ are zero and the identity, respectively. Thus the maps
$a\otimes u\mapsto u$ and $u\otimes a\mapsto u$ extend
$\C[\partial]$-linearly to $\Vir$-isomorphisms
$M_{1,0}\boxtimes U\to U$ and $U\boxtimes M_{1,0}\to U$.
They preserve the basis filtrations in both directions and are natural
since anchored morphisms send anchor levels to anchor levels.
The two maps of the triangle agree on $(u\otimes a)\otimes v$,
with common value $u\otimes v$, by \eqref{eq:alpha} on constant
products. These vectors span the anchor level and generate the source.
\end{proof}

Cheng and Kac~\cite[Example~2.2]{CK} construct Virasoro modules from
commuting endomorphisms $E,B$. Here the shift $B\mapsto B-1$ makes
the following equivalence symmetric monoidal.

\begin{corollary}\label{cor:vir-abelian}
The symmetric monoidal category $\mathcal B_{\mathrm D}$ is equivalent,
as a symmetric monoidal category, to the finite-dimensional
representations of the two-dimensional abelian Lie algebra.
\end{corollary}
\begin{proof}
Fix an ordered basis of the abelian Lie algebra. On $U_0=F_pU$ let
$E=E_U|_{U_0}$ and $B=B_U$ be as in Proposition~\ref{prop:vir-unit}.
Put $P(\lambda)=\partial\,1+E+\lambda B$ on
$\C[\partial]\otimes U_0$, where $1$ denotes the identity. On $U_0$
the action $L_\lambda L_\mu$ is given by
$P(\lambda)(P(\mu)+\lambda\,1)$, since a derivative in the second
action is shifted by $\lambda$. Subtracting the other order and the
bracket gives
\[
 \begin{aligned}
 &P(\lambda)(P(\mu)+\lambda\,1)
 -P(\mu)(P(\lambda)+\mu\,1)-(\lambda-\mu)P(\lambda+\mu)\\
 &\hspace{35mm}=(\mu-\lambda)(EB-BE).
 \end{aligned}
\]
Indeed the commutator of $P(\lambda),P(\mu)$ gives the right side,
and the remaining terms cancel by linearity in the parameter.
Thus the assignment $U\mapsto(U_0,E,B-1)$ gives a representation.
Conversely any two commuting endomorphisms of a finite-dimensional
space give $E,B-1$. The displayed identity and sesquilinearity make
the corresponding free module a $\Vir$-module. Giving its basis
degree one and anchor one satisfies the filtration bounds, since the
constant mode raises the level by at most one and the linear mode
preserves it. This proves essential surjectivity.

An anchored morphism restricts to a linear map on anchor levels
intertwining the two endomorphisms. Every such map extends uniquely
over $\C[\partial]$ and respects the actions and the shifted
filtrations. This proves full faithfulness. The formula in
Proposition~\ref{prop:vir-unit} sends each of $E$ and $B-1$ to the
sum of its actions on the two tensor factors. The unit corresponds
to the trivial representation, and on anchor levels the associator,
symmetry and unit maps are the usual vector space maps. Thus the
identifications on these levels give a symmetric monoidal equivalence.
\end{proof}

\subsection{Universality for a fixed tree}

We now return to Theorem~\ref{thm:arity}. In $\mathcal B$ the
additional relations introduced by intermediate products are read
directly from the indices of the tree.

\begin{corollary}\label{cor:tree-vir}
Let the leaves of a tree $B$ be nonzero objects of $\mathcal B$.
Then the projection $q_B$ of Proposition~\ref{prop:tree-quotient}
is an isomorphism if and only if, for every proper internal subtree,
all the leaves outside it satisfy \eqref{eq:D}.
\end{corollary}
\begin{proof}
Theorem~\ref{thm:arity} proves sufficiency. Choose a basis vector at
each leaf $i$ with excess $d_i$ and give each internal vertex $v$
a coefficient index $k_v\ge0$. For a subtree $S$ put
\[
 D(S)=\sum_{i\text{ a leaf of }S}d_i,\qquad
 K(S)=\sum_{v\text{ internal in }S}k_v .
\]
Lemmas~\ref{lem:normal} and~\ref{lem:vir-kernel} show that the
nested coefficients give a free basis of $\mathcal V_B$ subject
only to $K(B)\le D(B)$. Indeed, at an internal vertex before imposing
bounds the two assigned degrees add and decrease by $k_v+1$.
Thus the coefficient in $\mathcal U_S$ has assigned degree
$h(S)+D(S)-K(S)$. Only the root bound is used in $\mathcal V_B$.
In $W_B$, repeated application of \eqref{eq:vir-basis} imposes
$K(S)\le D(S)$ at \emph{every} internal vertex. Any coefficient
violating a bound maps to zero, since either a child has already
vanished or the bound at that vertex kills it.

If the hypothesis fails for a subtree $S$, choose a basis vector of
positive excess at a leaf outside $S$ and arbitrary basis vectors
elsewhere. Take $k_v=D(S)+1$ at the root of $S$ and all other indices
zero. Then $K(B)\le D(B)$, whereas $K(S)>D(S)$. This basis element
of $\mathcal V_B$ belongs to $\ker q_B$.
\end{proof}

\subsection{Rank-one quotients and extensions of Virasoro modules}
\label{subsec:ckw-desc}

The necessity argument also works when the inner kernels are larger
than their translation spans. The following observation explains why
a quotient taken with its original anchor is useful here.

\begin{lemma}\label{lem:quotient-obstruction}
Suppose each of $M,N,P$ has a surjective filtered homomorphism onto
a nonzero module in $\mathcal B$ with the same anchor as the source
and with the quotient filtration. If the last quotient fails
\eqref{eq:D}, the forward comparison on the original triple cannot
exist. If the first quotient fails \eqref{eq:D}, the reverse comparison
cannot exist.
\end{lemma}

\begin{proof}
Choose basis vectors of the three quotients of excesses $d,e,f$,
respectively, and lift them to $u,v,w$ in the corresponding levels.
For $f>0$ take $n=d+e+1$. The coefficient $\ell_{n,0}$ on the
lifts vanishes on the left since its inner coefficient is below
the inner bound. If the forward comparison existed, its image in
$W_R$ would vanish as well. Apply the homomorphism from $W_R$ to
the right iterated tensor of the quotients given by
Proposition~\ref{prop:bifunctor}. By \eqref{eq:A} the result is the
vector \eqref{eq:vir-forward-obstructions} with $k=0$ on the quotient
basis vectors. This is nonzero since $n\le d+e+f$.
For $d>0$ take $b=e+f+1$. The right coefficient $r_{0,b}$ on the
lifts vanishes by the right inner bound. Its prescribed reverse
image projects, by \eqref{eq:Ainverse}, to $\ell_{0,b}$ on the
quotient basis vectors. This survives by \eqref{eq:vir-two-bases}
since $b\le d+e+f$. In each case failure of \eqref{eq:D} on the
specified quotient provides a basis vector of the required positive
excess. No comparison on the quotient triple has been assumed.
\end{proof}

Recall the extensions of Cheng, Kac and Wakimoto
\cite[Theorems~3.1(ii)--(iv) and~3.2]{CKW} in the normalizations of
\cite[Sections~11--14]{I}. We use $x_0,x_1$ for the adapted basis
of a single extension. With $z=\partial+\alpha$ the action is
\begin{equation}\label{eq:ckw-action}
 L_\lambda x_0=(z+\bar\Delta\lambda)x_0,\qquad
 L_\lambda x_1=(z+\Delta\lambda)x_1+g(z,\lambda)x_0.
\end{equation}
Give $x_0$ the anchor degree and $x_1$ excess $j$. The adapted filtration
is compatible precisely when $j\ge j_{\min}$, with $j_{\min}$ as in
the table. Here $r,s,w$ are the cocycle parameters
of type \textup{(ii)}, with $(r,s,w)\ne(0,0,0)$.
\begin{equation}\label{eq:ckw-table}
\begin{array}{cclc}
\text{Type}&(\bar\Delta,\Delta)&g(z,\lambda)&j_{\min}\\ \hline
\text{(ii)} &(0,1)&rz\lambda+s\lambda^2+wz&
 \begin{cases}
  1 & (r,s)\ne(0,0),\\
  0 & r=s=0
 \end{cases}\\[2pt]
\text{(iii)}&(\bar\Delta,\bar\Delta+2)&\lambda^2(2z+\lambda)&2\\
\text{(iv)} &(\bar\Delta,\bar\Delta+3)&z\lambda^2(z+\lambda)&3
\end{array}
\end{equation}

For completeness we verify the identities for these representatives.
The two diagonal entries satisfy the rank-one identity above. For
the off-diagonal entry put
\[
 H_g(\lambda,\mu)=(z+\lambda+\Delta\mu)g(z,\lambda)
                   +(z+\bar\Delta\lambda)g(z+\lambda,\mu).
\]
The coefficient of $x_0$ in Jacobi on $x_1$ vanishes precisely when
\[
 J(g):=\frac{H_g(\lambda,\mu)-H_g(\mu,\lambda)}{\lambda-\mu}
               -g(z,\lambda+\mu)=0.
\]
The numerator is alternating, so the quotient is polynomial. On the
monomials in each row, expanding $(z+\lambda)^i$ for $i=0,1,2$
and cancelling $\lambda-\mu$ gives
\[
 \begin{array}{c|l|l}
 &g&J(g)\text{ in the same order}\\ \hline
 \text{(ii)}&z,\ z\lambda,\ \lambda^2&0,\ 0,\ 0\\
 \text{(iii)}&z\lambda^2,\ \lambda^3&0,\ 0\\
 \text{(iv)}&z^2\lambda^2,\ z\lambda^3&
   \bar\Delta\lambda^2\mu^2,\ -\bar\Delta\lambda^2\mu^2
 \end{array}
\]
Linearity proves the required identities. The extension term
$z^i\lambda^k$ requires $i\le j+1-k$ by the filtration bound, since
the leading derivative of $z^ix_0$ has order $i$. Taking the highest
$i$ in each nonzero $\lambda^k$-coefficient gives precisely
\eqref{eq:ckw-table}. Sesquilinearity extends these checks to
derivatives. On an input differentiated $b$ times the factor
$(\partial+\lambda)^b$ contributes $b-\ell$ output derivatives at
additional order $\ell$ in $\lambda$. This also verifies
\eqref{eq:X-module}.

These representatives are nonsplit. Indeed, a splitting would require
$g$ to be a linear combination of the homogeneous polynomials
\[
 B_m=(z+\bar\Delta\lambda)(z+\lambda)^m-(z+\Delta\lambda)z^m,
 \qquad m\ge0,
\]
as is seen by changing the lift $x_1$ by a polynomial multiple of
$x_0$. Only $B_m$ contributes in degree $m+1$. In type \textup{(ii)},
$B_0=-\lambda$ and $B_1=0$, which excludes every nonzero choice in
the table. In types \textup{(iii)} and \textup{(iv)} compare the
coefficients of $\lambda^2$ and $\lambda^3$ after removing their
respective powers of $z$. For $B_2$ the pair
$(1+2\bar\Delta,\bar\Delta)$ has determinant one against $(2,1)$.
For $B_3$ the pair $(3+3\bar\Delta,1+3\bar\Delta)$ has determinant
two against $(1,1)$. Thus neither cocycle can be removed.

\begin{corollary}\label{cor:ckw-directions}
For triples of the modules \eqref{eq:ckw-action} with any of the
adapted filtrations in \eqref{eq:ckw-table}, both equivalences
\eqref{eq:vir-directions} hold. Thus the forward comparison exists
precisely when the last factor has type \textup{(ii)} with
$r=s=0$ and $j=0$. The reverse comparison has the same criterion on
the first factor.
\end{corollary}

\begin{proof}
Modulo $\C[\partial]x_0$ each module maps onto $M_{\Delta,\alpha}$
with basis vector of excess $j$. This quotient and the source both
satisfy \eqref{eq:D} exactly when $j=0$, since their filtrations come
from the indicated bases. Lemma~\ref{lem:quotient-obstruction} proves
necessity in each direction and Theorem~\ref{thm:partial} proves
sufficiency.
\end{proof}

In types \textup{(iii)} and \textup{(iv)} the operator $E$ is scalar.
In type \textup{(ii)} it sends $x_0$ to $\alpha x_0$ and $x_1$ to
$\alpha x_1+wzx_0$. Thus \eqref{eq:vir-E} holds for $j\ge1$ even
when $w\ne0$. For $j=0$ compatibility and nonsplitting force
$r=s=0$ and $w\ne0$, so \eqref{eq:vir-E} fails. The quotient
argument covers triples involving such factors without using
\eqref{eq:vir-raw-kernel} for them. This is the case in which
\cite[\S14]{I} exhibits additional zero-mode relations.

\subsection{Two nonzero products beyond the necessity theorem}

The next examples have $M=P$, all anchors equal to one, and
$P$ free on $w_0,w_1$ of degrees $1,2$. In each case $N$ is free on
a generator $v$ of degree one. Both outer factors fail \eqref{eq:D}
because $P/\C[\partial]F_1P$ is free on the class of $w_1$.

\begin{example}\label{ex:vir-trivial}
Take $N=M_{1,0}$ and let $P$ be its direct sum with a free rank-one
module of trivial $\Vir$-action. Thus
$L_\lambda w_0=(\partial+\lambda)w_0$ and $L_\lambda w_1=0$.
The trivial summand is torsion-free, and $L_{(0)}-\partial$ acts on it
as $-\partial$. For any filtered intertwining operator $I$ on $N,P$
into a target in $\mathcal C_1$, Jacobi gives
\[
 L_\lambda I_\gamma(v,w_1)=-\gamma I_{\lambda+\gamma}(v,w_1).
\]
For a nonzero value the degree in $\gamma$ on the right would exceed
that on the left. Hence $I_\gamma(v,w_1)=0$. On $(v,w_0)$ the value
is a constant $y$ by the bound, and Jacobi reduces to
$L_\lambda y=-\gamma y+(\partial+\gamma+\lambda)y
=(\partial+\lambda)y$. Thus $y$ is precisely the possible image of
$v$ under a filtered homomorphism from $N$.
\end{example}

\begin{example}\label{ex:abelian-outer}
Let $R=\C[\partial]a$ be abelian, with $\deg a=3$, and set
\[
 a_\lambda v=0,\qquad a_\lambda w_0=\partial w_1,\qquad
 a_\lambda w_1=0.
\]
All double actions vanish, and $\partial w_1$ lies in level
$3=3+1-1$ as required. Here $I_\gamma(v,w_0)=y$ is again constant,
and Jacobi gives
\[
 a_\lambda y=(\partial+\gamma)I_\gamma(v,w_1).
\]
A nonzero value on $(v,w_1)$ would give positive degree in $\gamma$
on the right. Hence this value vanishes and $a_\lambda y=0$.
The possible $y$ are again precisely the images of $v$ under filtered
homomorphisms from $N$.
\end{example}

In both examples these prescriptions suffice. The value on derivatives
of orders $i,j$ of $v,w_0$ is $(-\gamma)^i(\partial+\gamma)^j y$,
whose coefficient of order $k$ lies in $F_{1+i+j-k}$, since
$y\in F_1$. All values involving derivatives of $w_1$ vanish.
On applying the two sesquilinearity rules, the two sides of Jacobi
acquire the same factor $(-\gamma)^i(\partial+\lambda+\gamma)^j$.
Derivatives of the algebra generator multiply both sides by powers
of $-\lambda$. The universal property, with $y=v$ for the universal
operator, gives $N\boxtimes P\simeq N$. Transposition gives
$P\boxtimes N\simeq N$, with the same constant value on $(w_0,v)$.

It follows that both nested operators on $(P,N,P)$ take the constant
value $v$ on $(w_0,v,w_0)$ under these identifications and vanish
on the remaining basis triples. The prescribed change of variables
identifies these values, and the translation identities extend the
equality to all derivatives. Thus the canonical comparison is an
isomorphism of nonzero modules in each example, despite the failure
of \eqref{eq:D} at both ends.

\subsection{An associative family with a nonzero common kernel}

The abelian example extends to an entire tensor-closed subcategory.
It also permits a direct comparison of associativity and universality
for trilinear operations.

\begin{proposition}\label{prop:Pk}
For the abelian algebra of Example~\ref{ex:abelian-outer}, let
$P_k$, $k\in\Z_{\ge0}$, be free with basis $w_0,w_1$ of degrees
$1,2$, anchor one, and
\[
 a_\lambda w_0=(\partial-k\lambda)w_1,\qquad a_\lambda w_1=0.
\]
Then $P_k\boxtimes P_\ell\simeq P_{k+\ell+1}$.
The full subcategory of objects isomorphic to the $P_k$ is symmetric
semimonoidal under the canonical comparisons. None of its objects
satisfies \eqref{eq:D}.
\end{proposition}
\begin{proof}
All double actions vanish, and the zeroth and first modes on $w_0$
take values in levels three and two, as required. For a filtered
intertwining operator into $W\in\mathcal C_1$ write
$I_{ij}(\gamma)$ for its value on basis vectors of indices $i,j$ in
the two modules. By the bound,
\[
 I_{00}=c,\qquad I_{10}=b_1+\gamma t_1,\qquad
 I_{01}=b_2+\gamma t_2 .
\]
Jacobi on the first pair gives
\[
 a_\lambda c=-(\gamma+(k+1)\lambda)I_{10}(\gamma+\lambda)
              +(\partial+\gamma-\ell\lambda)I_{01}(\gamma).
\]
The coefficients of $\gamma^2$ and $\gamma\lambda$ yield $t_1=t_2$
and $(k+\ell+2)t_1=0$. Since $k,\ell\ge0$, both vanish. The
coefficient of $\gamma$ gives $b_1=b_2=b$, and we get
\[
 a_\lambda c=(\partial-(k+\ell+1)\lambda)b,\qquad
 a_\lambda b=(\partial+\gamma-\ell\lambda)I_{11}(\gamma),
\]
where the second identity uses the pair of indices $1,0$.
Comparison of the highest power of $\gamma$ gives $I_{11}=0$ and
$a_\lambda b=0$.

Conversely, take $c\in F_1W$ and $b\in F_2W$ with these actions.
The matrix of values
$\left(\begin{smallmatrix}c&b\\ b&0\end{smallmatrix}\right)$
satisfies Jacobi, since the off-diagonal pairs only involve
$I_{11}$ on the right and the last pair has zero actions. The extension
to derivatives by $(-\gamma)^i(\partial+\gamma)^j$ respects the levels
and Jacobi as in Example~\ref{ex:abelian-outer}. Such choices are
precisely filtered homomorphisms from $P_{k+\ell+1}$, proving the
product formula.

On three basis inputs both nested products have the same value in
$P_{k+\ell+m+2}$ for factors $P_k,P_\ell,P_m$. It is $w_0$ if all
indices are zero, $w_1$ if exactly one index is one, and zero otherwise.
These constant values are unchanged by the parameter substitution,
which respects translation on every input. This gives the canonical
associativity isomorphism. For a triple $X$ isomorphic to
$P=(P_k,P_\ell,P_m)$, choose an isomorphism of triples $f:X\to P$
and set
\[
 \alpha_X=W_R(f)^{-1}\alpha_P W_L(f),
\]
where $W_L(f)$ and $W_R(f)$ are the maps induced on the two
iterations. By Proposition~\ref{prop:bifunctor} these maps act on
each nested coefficient by applying the three components of $f$
to the inputs. Thus $\alpha_X$ satisfies \eqref{eq:alpha}.
Theorem~\ref{thm:exact} now gives independence of the choice of $f$
by uniqueness, as well as naturality. The pentagon and both hexagons follow from
Theorem~\ref{thm:coherence}. Finally the quotient in \eqref{eq:D} is
free of rank one for each $P_k$.
\end{proof}

\begin{example}[Associativity without trilinear universality]
\label{ex:proper}
Take three copies of $P_0$, the module $P$ of
Example~\ref{ex:abelian-outer}.
Thus $a_\lambda w_0=\partial w_1$, $a_\lambda w_1=0$, and the degrees
of $w_0,w_1$ are $1,2$ with anchor one. We will show that
\[
 \rank\mathcal V=3,\qquad
 \ker\pi_L=\ker\pi_R\ne0,\qquad
 \rank W_L=\rank W_R=2 .
\]
In particular, the two iterations represent the same proper subspace
of bounded trilinear operations for some targets.

For an operation as in Proposition~\ref{prop:trilinear} with target
$W\in\mathcal C_1$, write $H_{ijk}=H_{\gamma,\mu}(w_i,w_j,w_k)$.
Its total degree in $\gamma,\mu$ is at most $i+j+k$.
We claim that all solutions on the basis triples have the form
\begin{equation}\label{eq:proper-family}
 \begin{aligned}
 H_{000}&=y, & H_{001}&=z+(\gamma-\mu)t,\\
 H_{100}&=z+(\partial+\gamma+2\mu)t,
      & H_{010}&=z-(\partial+2\gamma+\mu)t,
 \end{aligned}
\end{equation}
with the remaining four values zero, where
\begin{equation}\label{eq:proper-action}
 y,t\in F_1W,\qquad z\in F_2W,\qquad
 a_\lambda y=(\partial-2\lambda)z,\qquad a_\lambda z=a_\lambda t=0.
\end{equation}

Indeed, the action on $H_{000}$ gives
\begin{equation}\label{eq:proper-low}
 \begin{aligned}
 a_\lambda H_{000}={}&-(\gamma+\lambda)H_{100}(\gamma+\lambda,\mu)
   -(\mu+\lambda)H_{010}(\gamma,\mu+\lambda)\\
 &+(\partial+\gamma+\mu)H_{001}(\gamma,\mu).
 \end{aligned}
\end{equation}
Write the linear parts of $H_{100},H_{010},H_{001}$ as
$b\gamma+c\mu$, $d\gamma+e\mu$, $f\gamma+g\mu$, respectively.
Comparison at $\gamma^2,\mu^2,\gamma\mu,\lambda\gamma,\lambda\mu$
gives
\[
 f=b,\quad g=e,\quad c+d=f+g,\quad d=-2b,\quad c=-2e .
\]
Thus $e=-b$. Put $t=b$, $y=H_{000}$ and $z=H_{001}(0,0)$.
The coefficients of $\gamma,\mu$ at $\lambda=0$ in
\eqref{eq:proper-low} give the constant terms $z+\partial t$ and
$z-\partial t$ of $H_{100}$ and $H_{010}$. Substitution gives
$a_\lambda y=(\partial-2\lambda)z$. In fact the coefficient of $t$
on the right is the zero polynomial
\[
 -(\gamma+\lambda)(\partial+\gamma+\lambda+2\mu)
 +(\mu+\lambda)(\partial+2\gamma+\mu+\lambda)
 +(\partial+\gamma+\mu)(\gamma-\mu).
\]

Put $B=H_{110}$, $C=H_{101}$ and $E=H_{011}$. At $\lambda=0$ the
action on the three linear polynomials gives
\[
 \begin{aligned}
 a_{(0)}H_{100}&=-\mu B+(\partial+\gamma+\mu)C,\\
 a_{(0)}H_{010}&=-\gamma B+(\partial+\gamma+\mu)E,\\
 a_{(0)}H_{001}&=-\gamma C-\mu E.
 \end{aligned}
\]
For $k=2$ and then $k=1$, compare the parts of degree $k+1$, writing
$B_k,C_k,E_k$ for the homogeneous parts of degree $k$. This gives
\[
 \mu B_k=(\gamma+\mu)C_k,\quad
 \gamma B_k=(\gamma+\mu)E_k,\quad \gamma C_k+\mu E_k=0 .
\]
Hence $2\gamma\mu B_k=0$, so all three parts vanish. This uses
injectivity of multiplication by a nonzero scalar polynomial on
$W[\gamma,\mu]$. Now $B,C,E$ are constants. Comparing the linear
terms of the first two action identities gives, with $u=a_{(0)}t$,
\[
 u=C,\qquad 2u=C-B,\qquad -2u=E-B,\qquad -u=E .
\]
These imply $B=C=E=0$. The equation
$a_{(0)}B=(\partial+\gamma+\mu)H_{111}$ forces $H_{111}=0$ by
degree. For arbitrary $\lambda$, the right side of the action
identity on $H_{001}$ now vanishes, so $a_\lambda z=a_\lambda t=0$.

Conversely, \eqref{eq:proper-family} and \eqref{eq:proper-action}
satisfy \eqref{eq:proper-low}, and both sides of all other action
identities vanish. The filtration bounds hold on generators. For
derivative orders $i,j,k$ the translation rules multiply the values
by $(-\gamma)^i(-\mu)^j(\partial+\gamma+\mu)^k$, preserving the
bounds. Both sides of the action identity acquire this factor with
$\partial$ replaced by $\partial+\lambda$. On the free module with
basis $y,t,z$ of degrees $1,1,2$, the action \eqref{eq:proper-action}
is compatible since $\partial z$ and $z$ have degrees three and two,
and double actions vanish. Each choice in \eqref{eq:proper-action}
gives a unique filtered homomorphism from this module to $W$.
Thus it represents the operations and is identified with $\mathcal V$
by Proposition~\ref{prop:trilinear}.

Identify both iterations with $P_2$ by Proposition~\ref{prop:Pk}.
On the basis triples of indices $000$ and $001$ both nested
products have constant values $w_0$ and $w_1$, respectively.
Comparing the constant terms and the coefficient of $\gamma$ in
\eqref{eq:proper-family} shows that both projections send
\[
 y\longmapsto w_0,\qquad z\longmapsto w_1,\qquad t\longmapsto 0.
\]
Since $y,z,t$ and $w_0,w_1$ are free bases of $\mathcal V$ and
$P_2$, respectively, we obtain
\[
 \ker\pi_L=\ker\pi_R=\C[\partial]t .
\]
The canonical reassociation is therefore an isomorphism.
The universal operation with target $\mathcal V$ factors through
neither iteration.

The failure of universality in $\mathcal C_1$ is already detected by
the free rank-one module $\C[\partial]u$ with trivial action and
$u$ of degree one. Taking $y=z=0$ and $t=u$ in
\eqref{eq:proper-family}--\eqref{eq:proper-action} gives an operation
that factors through neither iteration. For a target $P_k$, however,
$t\in F_1P_k=\C w_0$ and $a_\lambda t=0$ force $t=0$, since
$a_\lambda w_0=(\partial-k\lambda)w_1\ne0$. Thus every bounded
trilinear operation on this triple with target $P_k$ factors
through both iterations.
\end{example}

\end{document}